\pdfoutput=1
\documentclass[a4paper,11pt]{article}
\usepackage[T1]{fontenc}
\usepackage[utf8]{inputenc}
\usepackage{lmodern}
\usepackage{amsmath,amssymb,mathtools,amsthm}
\usepackage{geometry}
\usepackage{enumitem,fancyhdr,xcolor}
\definecolor{ink}{HTML}{163F56}
\definecolor{link}{HTML}{13536B}
\usepackage[colorlinks=true,linkcolor=ink,citecolor=link,urlcolor=link,bookmarksnumbered=true]{hyperref}
\hypersetup{
  pdftitle={Existence of Weak Solutions to a Two-Component Cross-Diffusion System with a Common Pressure, Nonlocal Interactions, and Growth},
  pdfauthor={Shimpei Makida, Hideki Murakawa}
}
\usepackage{bookmark}
\renewcommand{\subsectionmark}[1]{}

\newtheoremstyle{paperthm}{8pt}{8pt}{\itshape}{}{\sffamily\bfseries\color{ink}}{.}{.55em}{}
\newtheoremstyle{paperdef}{8pt}{8pt}{\normalfont}{}{\sffamily\bfseries\color{ink}}{.}{.55em}{}
\theoremstyle{paperthm}
\newtheorem{theorem}{Theorem}[section]
\newtheorem{proposition}[theorem]{Proposition}
\newtheorem{lemma}[theorem]{Lemma}
\newtheorem{corollary}[theorem]{Corollary}
\theoremstyle{paperdef}
\newtheorem{definition}[theorem]{Definition}
\numberwithin{equation}{section}
\setlist[enumerate]{leftmargin=2.4em,label=\textup{(\roman*)},itemsep=.3em,topsep=.3em}
\setlist[itemize]{leftmargin=1.5em,topsep=.3em,itemsep=.3em}
\newcommand{\dt}[1]{\frac{\partial #1}{\partial t}}
\newcommand{\Div}{\operatorname{div}}
\newcommand{\eps}{\varepsilon}
\newcommand{\dd}{\,\mathrm d}
\newcommand{\nn}[1]{\left\|#1\right\|}
\newcommand{\ip}[2]{\left\langle #1,#2\right\rangle}
\newcommand{\ind}{\boldsymbol 1}
\newcommand{\su}{\operatorname*{ess\,sup}}
\newcommand{\loc}{\mathrm{loc}}
\newcommand{\pr}{\mathcal P}
\newcommand{\KK}{\mathcal K}
\newcommand{\TT}{\mathbb T}
\newcommand{\R}{\mathbb R}
\newcommand{\arx}[1]{\href{https://arxiv.org/abs/#1}{arXiv:#1}}
\newcommand{\doi}[2]{\href{https://doi.org/#1}{#2}}
\allowdisplaybreaks[2]
\begin{document}

\thispagestyle{plain}
\begin{center}
 {\LARGE\bfseries Existence of Weak Solutions to a Two-Component\\[3pt]
 Cross-Diffusion System with a Common Pressure,\\[3pt]
 Nonlocal Interactions, and Growth\par}
 \vspace{1.2em}
 {\large Shimpei Makida\qquad Hideki Murakawa\par}
 \vspace{.5em}
 {\small Faculty of Advanced Science and Technology, Ryukoku University,\\
 1-5 Yokotani, Seta Oe-cho, Otsu, Shiga 520-2194, Japan\par}
\end{center}
\vspace{.4em}
\begin{abstract}
We prove the existence of global weak solutions to a two-component cross-diffusion system with growth on a flat torus $\Omega$ of arbitrary dimension.
The components share a pressure determined by the total density $\rho=u_1+u_2$. External fields and nonlocal interactions may induce different advective velocities.
If the advection coefficients vanish and the growth rates are nonpositive at a saturation density $R$, we construct solutions that preserve the bound $\rho\le R$ whenever it holds initially.
If the convolution kernels are bounded and suitable conditions hold at high densities, we obtain a uniform-in-time bound on $\rho$ for arbitrary bounded nonnegative initial data.
Both cases allow vacuum and mixing.
The key step is to identify the individual pressure fluxes in the vanishing viscosity limit.
Away from vacuum and saturation, we derive a differential inequality in $k>0$ from the equations for $\rho_n\sin(kq_n)$ and $\rho_n\cos(kq_n)$, where $\rho_n$ is the approximate total density and $q_n=u_{1,n}/\rho_n$ on $\{\rho_n>0\}$.
For fixed initial data, this inequality and a localized energy identity yield a subsequence along which the gradients of the approximate diffusion potentials converge strongly in $L^2(\Omega\times(0,T))$ for every $T>0$.
\end{abstract}

\section{Introduction}\label{sec:intro}

In multicellular tissues, cells migrate while adhering to neighboring cells.
This motion can lead to cell sorting, in which cells of the same type aggregate from an initially mixed population.
Armstrong et al.~\cite{APS} proposed a continuum model in which the adhesion-induced velocity is given by an integral of the cell density over the region within a sensing radius.
Murakawa and Togashi~\cite{MT} reformulated the basic cell movement in terms of population pressure.
Carrillo et al.~\cite{CMSTT} further incorporated density saturation, so that adhesion-driven transport weakens as the local density approaches saturation.
Let $u_1(x,t)$ and $u_2(x,t)$ denote the densities of two cell types, and let $\rho=u_1+u_2$ be the total density.
In the specific model studied by Carrillo et al.~\cite{CMSTT}, the pressure is $\rho$ and the saturation factor is $1-\rho$.
In this paper, we take the pressure and the saturation factor to be $\rho^m$ and $1-\rho^m$, respectively, and consider the following system under periodic boundary conditions:
\begin{equation}\label{eq:adh}
 \dt{u_i}=\Div\big(u_i\nabla\rho^m\big)
  -\Div\Big(u_i(1-\rho^m)\Big[\nabla K*\sum_{j=1}^2a_{ij}u_j\Big]\Big)
  +\beta_i u_i\Big(1-\frac{\rho}{\kappa_i}\Big),\quad i=1,2.
\end{equation}
Here $m>0$ is a constant.
In the systems considered here, the densities, external fields, potentials, and interaction kernels are periodic in space, and $*$ denotes spatial convolution on the torus.
On the right-hand side of \eqref{eq:adh}, the first term models diffusion due to the population pressure $\rho^m$ common to both species, and the second term models transport by nonlocal adhesion.
The gradient $\nabla K$ of the interaction kernel $K$ determines the direction and weight of the adhesive interaction within the sensing radius. The entry $a_{ij}$ of the adhesion matrix specifies the effect of species $j$ on the motion of species $i$.
The third term models logistic growth depending on the total density, where $\beta_i\ge 0$ is the intrinsic growth rate and $\kappa_i>0$ is a parameter representing the carrying capacity.

Aggregation--diffusion systems combining population-pressure diffusion and nonlocal interactions are also used to describe swarm formation and collective movement of biological populations.
For two-species systems, previous studies have addressed the construction of steady states and traveling waves, local approximations of short-range interactions, and the existence of global weak solutions in one space dimension~\cite{CHS,FBC,Skr}.
Allowing a species-dependent external potential as well, we consider the system
\begin{equation}\label{eq:aggdiff}
 \dt{u_i}=\Div\big(u_i\nabla p(\rho)\big)
  +\Div\Big(u_i\nabla\Big(V_i+\sum_{j=1}^2 W_{ij}*u_j\Big)\Big),\quad i=1,2.
\end{equation}
Here the common pressure $p$ satisfies $p'(s)=s^{\alpha-2}$ for $s>0$, with $\alpha>0$.
The function $V_i(x)$ is the external potential for species $i$, and $W_{ij}(x)$ is the interaction potential representing attraction or repulsion exerted by species $j$ on species $i$.
Because $W_{12}$ and $W_{21}$ can be chosen independently, the system can also describe asymmetric interactions, for instance when one species is attracted to the other while the second avoids the first.

In both the nonlocal adhesion system \eqref{eq:adh} and the aggregation--diffusion system \eqref{eq:aggdiff}, the velocity induced by the pressure gradient is common to both components, whereas the advective velocities may differ between components.
For example, in \eqref{eq:adh}, the adhesion-induced velocities may differ if the two rows of the adhesion matrix $(a_{ij})$ differ, even when the cross-adhesion coefficients are symmetric ($a_{12}=a_{21}$).
In this paper, we treat these models---including asymmetric cross-adhesion coefficients ($a_{12}\ne a_{21}$)---in a unified way through the following two-component cross-diffusion system:
\begin{equation}\label{eq:system}
 \dt{u_i}
 =\Div\big(u_i\nabla p(\rho)-u_i v_i\big)+f_i(u),\qquad
 v_i=g_i(\rho) B_i[u],\quad f_i(u)=u_i r_i(\rho),\quad i=1,2.
\end{equation}
Here we write $u=(u_1,u_2)$, denote the initial data by $u_{i,0}(x)$, and set the initial total density $\rho_0=u_{1,0}+u_{2,0}$.
The common pressure $p(\rho)$ models diffusion caused by crowding.
The advective velocity $v_i$ of component $i$ is the product of the velocity field $B_i[u]$, determined by an external field and nonlocal interactions, and a density-dependent advection coefficient $g_i(\rho)$.
The net per capita growth rate $r_i(\rho)$ may be negative.
System \eqref{eq:adh} corresponds to the choice $p(s)=s^m$, $g_i(s)=1-s^m$, $B_i[u]=\nabla K*\sum_{j=1}^2 a_{ij}u_j$, and $r_i(s)=\beta_i(1-s/\kappa_i)$.
System \eqref{eq:aggdiff} corresponds to $g_i\equiv 1$, $r_i\equiv 0$, and $B_i[u]=-\nabla V_i-\sum_{j=1}^2 \nabla W_{ij}*u_j$.

In this paper, we construct global weak solutions to \eqref{eq:system} on a flat torus of arbitrary spatial dimension (Theorem~\ref{thm:existence}).
To obtain a uniform-in-time upper bound on the total density, we consider two sets of conditions.

Under \ref{case:A}, we assume $g_i(R)=0$ and $r_i(R)\le 0$ at a saturation density $R>0$.
Starting from initial data with $\rho_0\le R$, we obtain a weak solution that preserves the density constraint $\rho\le R$ for all time.
In \eqref{eq:adh}, for instance, adhesion-driven transport vanishes at the saturation density $R=1$.
If $\kappa_i\le 1$ for both species, then the growth terms are also nonpositive at $\rho=1$.
Thus, if the kernel $K$ satisfies the condition stated in Section~\ref{sec:results} and $\rho_0\le 1$, there exists a global weak solution satisfying $\rho\le 1$.
In this case, the coefficients need not be defined for densities larger than $1$.
On the other hand, if $\beta_i>0$ and $\kappa_i>1$, then the total density may exceed $1$ even when $\rho_0=1$.
Indeed, a spatially homogeneous solution consisting solely of the $i$-th component evolves according to the logistic ordinary differential equation and increases from $1$ toward $\kappa_i$.

Under \ref{case:B}, the coefficients are defined for all nonnegative densities, and the convolution kernels appearing in the velocity fields $B_i[u]$ are assumed to be bounded.
Combining this boundedness with the suppression of growth at high densities and the integral condition \eqref{eq:tail} on the pressure and advection coefficients, we derive a uniform-in-time $L^\infty$ upper bound on $\rho$ depending on the initial data and the coefficients.
If \eqref{eq:adh} is applied directly for $\rho>1$, the factor $1-\rho^m$ becomes negative and the direction of advection reverses.
Even in this case, if we add the condition $\nabla K\in L^\infty$ to the assumption on $K$ in Section~\ref{sec:results}, then a global weak solution exists for arbitrary $\kappa_i>0$ and arbitrary bounded nonnegative initial data (Section~\ref{sec:uncap}).
In particular, $\rho_0$ may exceed $1$ on part of the domain.

The ranges of applicability of \ref{case:A} and \ref{case:B} overlap, but neither contains the other.
Consider a system without growth, with $\rho_0\le 1$ and smooth external fields and kernels.
If $p(s)=s-s^2/2$ and $g_i(s)=1-s$ on $[0,1]$, then \ref{case:A} applies, whereas $p'(1-)=0$ prevents any extension satisfying $p'>0$ on all of $(0,\infty)$.
Conversely, if $p(s)=s$ and $g_i(s)=1$, then \ref{case:B} applies, whereas no saturation density $R$ satisfies $g_i(R)=0$.

Population dispersal driven by the gradient of the total density has been studied since Busenberg and Travis~\cite{BT} and Gurtin and Pipkin~\cite{GPip}.
To see the diffusive structure of \eqref{eq:system}, suppose first that the densities are smooth and that $\rho$ lies in the interior of the density interval.
The diffusion matrix is $p'(\rho)(u_1,u_2)^{\mathsf T}(1,1)$, which has rank one because $p'(\rho)>0$.
Hence diffusion does not act directly on variations in composition that increase one component and decrease the other while keeping the total density unchanged.
Introducing the diffusion potential $\Phi$ by $\Phi'(s)=s p'(s)$ and the component fractions $q_i=u_i/\rho$, we can write the pressure flux of each component as $u_i\nabla p(\rho)=q_i\nabla\Phi(\rho)$.
Adding the equations for the two components shows that the total density satisfies
\begin{equation}\label{eq:totalintro}
 \dt{\rho}=\Delta\Phi(\rho)
       -\Div\big(\rho v_2+u_1(v_1-v_2)\big)+\sum_{i=1}^2 u_i r_i(\rho).
\end{equation}
If $v_1=v_2$, the advective flux reduces to $\rho v_2$.
When the two advective velocities differ, strong convergence of the approximate advective velocities and weak convergence of the first component density still determine the weak limit of the term corresponding to $u_1(v_1-v_2)$.
However, the identity \eqref{eq:localenergy} comparing the local energies contains the inner product of this term with the error in the gradient of the diffusion potential.
Since only weak convergence is initially available for the gradient error as well, passing to the limit in this inner product is nontrivial.

A similar difficulty arises in the individual pressure fluxes $q_i\nabla\Phi(\rho)$.
If both $q_i$ and $\nabla\Phi(\rho)$ oscillate along an approximating sequence, the limit of their product cannot be determined from their individual weak limits alone.
By contrast, for the growth terms $u_i r_i(\rho)$, strong convergence of the total density implies strong convergence of the growth rates $r_i(\rho)$, so weak convergence of the component densities suffices to identify the limit.

For two-component systems moving with a common velocity, Bertsch et al.~\cite{BHIM} constructed solutions that preserve segregation in a contact inhibition model, and Gwiazda et al.~\cite{GPSG} established strong compactness of the pressure gradient in a tissue growth model.
Price and Xu~\cite{PX} constructed weak solutions in multidimensional bounded domains when both species have equal mobilities, using the porous medium equation satisfied by the total density.
Jacobs~\cite{JacobsE,JacobsL} developed an existence theory for systems with general pressures and reactions, and studied common flows and preservation of segregation.
Regarding the incompressible limit of tissue growth models, Bubba et al.~\cite{BPPS} analyzed the Hele-Shaw limit in one space dimension, and D\k{e}biec et al.~\cite{DPSV} treated coupling through Brinkman's law in arbitrary spatial dimension.

For systems with species-dependent external potentials, Kim and M\'esz\'aros~\cite{KM} used a variational time discretization to identify the sum of the fluxes in arbitrary dimension.
They also showed that the individual fluxes can be identified if the approximate density of one component converges almost everywhere in space and time.
When linear self-diffusion remains in each component, Laborde~\cite{Laborde} proved existence for systems with a common congestion effect and different external fields.
For one-dimensional periodic systems, M\'esz\'aros and Parker~\cite{MP1} and Elbar and Santambrogio~\cite{ES} assumed that the logarithm of the ratio of the initial densities has bounded variation.
The former constructed solutions for logarithmic pressure, and the latter also treated fast diffusion.
On a bounded interval with no-flux boundary conditions, M\'esz\'aros and Parker~\cite{MP2} proved existence under assumptions that allow segregation and require the initial fraction $u_{1,0}/\rho_0$ to admit a representative of bounded variation.
Santambrogio and Schulz~\cite{SS} constructed segregated solutions on the real line using the cumulative mass of the total density as a coordinate.
Skrzeczkowski~\cite{Skr} constructed global weak solutions to the real-line counterpart of \eqref{eq:aggdiff} for every $\alpha>0$, allowing species-dependent external fields and nonlocal interactions.
He assumed that the initial densities are bounded and integrable and have finite first absolute moments, with no restriction on how the two species mix.
In addition to strong convergence of the total density and of $\partial_x\rho^\alpha$, strong convergence of each component is proved on the vacuum set and on the set where the two advective velocities differ.
That proof uses the space-time div--curl lemma and describes the correlation between oscillations of the composition and $\partial_x\rho^\alpha$ via Young measures.
In the present paper, for \eqref{eq:aggdiff} on the $N$-dimensional flat torus, we construct global weak solutions whenever $\alpha>0$ and $\alpha\ge 1-1/N$ under the assumptions of Corollary~\ref{cor:power}.
A one-dimensional system in which different mobilities multiply the pressure gradient itself has been studied by Elbar~\cite{Elbar}; in our paper, the pressure-driven velocity is common to both components.

Di Francesco et al.~\cite{DEF} proved existence for cross-diffusion systems allowing asymmetric interactions, but the coercivity assumed on their diffusion energy fails in the compositional direction when the energy depends only on the total density.
Jang and Mellet~\cite{JM}, in studying a multiphase sharp-interface limit, used solutions satisfying the continuity equation for each component together with a constitutive law for the total flux.
In our work, we fix the interaction range under periodic boundary conditions and determine the two individual fluxes of \eqref{eq:system} in multiple dimensions without assuming strong compactness of the component densities.

Our proof constructs approximate solutions by adding the same artificial viscosity to both components and then passes to the vanishing viscosity limit.
In an alternative proof for $\alpha\le 2$, Skrzeczkowski~\cite{Skr} used the equation satisfied by $u_1^2/\rho$.
Here, on the set where the total density of the approximate solution is positive, we set $q=u_1/\rho$ and generalize $u_1^2/\rho=\rho q^2$ to $\rho h(q)$; we then derive the equation satisfied by this quantity away from vacuum and saturation.
In one space dimension, combining two equations in the two variables $(x,t)$ produces a determinant of densities and fluxes.
In higher dimensions, however, the fluxes are vector-valued, so two divergence equations do not yield directional determinants in the same way.
To overcome this, we introduce a regularization of the orthogonal projection onto gradient fields in the Helmholtz decomposition and combine two equations antisymmetrically (Lemma~\ref{lem:pair}).
The use of differential constraints to identify limits of products connects our argument to the theory of compensated compactness of Murat and Tartar~\cite{Murat,TartarCC}.
The pairing of equations is related to the interaction identity of Golse and Perthame~\cite{GolsePerthame}.
Like H-measures and microlocal defect measures~\cite{TartarH,Gerard}, our approach detects oscillations according to the direction of the spatial frequency.
Here we isolate the gradient component that contributes to the pressure flux and estimate its size directly.

The key step is the choice of the functions $h$ in the two equations.
Because $q h(q)$ appears in the flux, choosing $h(q)=\sin(kq)$ and $h(q)=\cos(kq)$ gives
\[
 \frac{\mathrm d}{\mathrm dk}\sin(kq)=q\cos(kq),\qquad
 \frac{\mathrm d}{\mathrm dk}\cos(kq)=-q\sin(kq),
\]
which converts multiplication by the composition $q$ into differentiation with respect to the frequency parameter $k$.
For a fixed cutoff supported away from vacuum and saturation, the nonnegative quantity $Y_n(k)$ defined in \eqref{eq:Y} is bounded uniformly in $n$ and $k$.
By the local energy comparison, the coefficient of $k^2$ in the expansion of $Y_n$ at the origin bounds the squared local $L^2$ error in the gradient of the diffusion potential from above, up to $o(1)$.
If this local error did not tend to zero, the differential inequality \eqref{eq:key} would yield a subsequence and a constant $c>0$ such that $\liminf_{n\to\infty}Y_n(k)\ge c k^2$ along that subsequence for every $k>0$.
Letting $k\to\infty$ would contradict the uniform bound.
This proves strong local $L^2$ convergence of the gradients away from vacuum and saturation.

The rest of the paper is organized as follows.
In Section~\ref{sec:results}, we introduce the notation, state the assumptions, and present the main results.
In Section~\ref{sec:approx}, we construct approximate solutions with a common artificial viscosity and establish viscosity-independent a priori estimates.
In Section~\ref{sec:local}, we compare the local energies of the total density and derive the equation for the composition of the approximate solutions away from vacuum and saturation.
In Section~\ref{sec:identification}, we prove the central flux identification lemma.
In Section~\ref{sec:limit}, we extend the passage to the limit to include the vacuum and saturation sets, thereby completing the proof of \ref{case:A}; we also discuss constraints on oscillations of the components, energy concentration at the initial time, and extensions to transitions between species and nonlocal competition.
In Section~\ref{sec:uncap}, we prove \ref{case:B} by comparing excess masses and apply the result to power-law diffusion systems.
Finally, Section~\ref{sec:conclusion} summarizes the main findings of the paper.

\section{Assumptions and main results}\label{sec:results}

\subsection{Notation and assumptions}

Let $N\ge 1$ and $L>0$, and take the spatial domain to be the flat torus $\Omega=\TT_L^N=\R^N/(2L\mathbb Z)^N$.
Functions on $\Omega$ are identified with functions on $\R^N$ that are $2L$-periodic in each spatial coordinate, and spatial integration is taken with respect to the Lebesgue measure on the fundamental domain $[-L,L)^N$.

For $T>0$, we set $Q_T=\Omega\times(0,T)$ and also write $w(t)$ for $w(\cdot,t)$.
The symbols $\nabla$, $\Div$, and $\Delta$ denote the spatial differential operators.
We denote the dual space of the Sobolev space $H^1(\Omega)$ by $H^{-1}(\Omega)$, and write $\ip{\cdot}{\cdot}$ for the duality pairing between $H^{-1}(\Omega)$ and $H^1(\Omega)$.
We omit the spatial domain $\Omega$ in notation such as $L^2(0,T;H^1)$ when no confusion can arise.

For $K,w\in L^1(\Omega)$, we define the periodic convolution and Fourier coefficients by
\[
 (K*w)(x)=\int_\Omega K(x-y)w(y)\dd y,\qquad
 \widehat K(\xi)=\int_\Omega e^{-\mathrm i\xi\cdot x}K(x)\dd x
 \quad\big(\xi\in(\pi/L)\mathbb Z^N\big).
\]
The convolution integral is well defined for almost every $x\in\Omega$.
When $K$ is vector-valued, both operations are defined componentwise in the same way.

For bounded densities $u_1$ and $u_2$, we define the velocity field $B_i[u]$ in \eqref{eq:system} using a time-independent external field $E_i$ and vector-valued interaction kernels $\KK_{ij}$ by
\begin{equation}\label{eq:fields}
 B_i[u](x,t)=E_i(x)+\sum_{j=1}^2\big(\KK_{ij}*u_j(\cdot,t)\big)(x).
\end{equation}
In what follows, the species indices $i$ and $j$ take the values $1$ and $2$.

The density interval is $[0,R]$ for some $R>0$ in case \ref{case:A} and $[0,\infty)$ in case \ref{case:B}.
On this interval, we define the diffusion potential appearing in the equation \eqref{eq:totalintro} for the total density by
\begin{equation}\label{eq:phi}
 \Phi(s)=\int_0^s y p'(y)\dd y.
\end{equation}
We first state the assumptions common to both cases:
\begin{enumerate}[label=\textup{(H\arabic*)},ref=\textup{(H\arabic*)},
                  leftmargin=3.2em]
 \item\label{H:fields}
 $E_i\in L^\infty(\Omega;\R^N)$, $\Div E_i\in L^1(\Omega)$ in the sense of distributions, and $\KK_{ij}\in L^1(\Omega;\R^N)$ satisfies
 \begin{equation}\label{eq:kernels}
  \sup_{\xi\in(\pi/L)\mathbb Z^N}|\xi\cdot\widehat{\KK}_{ij}(\xi)|<\infty.
 \end{equation}
 \item\label{H:p}
 In the interior of the density interval, $p$ is of class $C^1$ and $p'>0$.
 Moreover, $\int_0^b s p'(s)\dd s<\infty$ for every $b>0$ in the density interval.
 \item\label{H:g}
 $g_i$ is continuous on the density interval and locally Lipschitz continuous in its interior.
 \item\label{H:init}
 $u_{i,0}\in L^\infty(\Omega)$ and $u_{i,0}\ge 0$ almost everywhere in $\Omega$.
 \item\label{H:reaction}
 $r_i$ is continuous on the density interval.
\end{enumerate}
In addition to \ref{H:fields}--\ref{H:reaction}, we impose one of the following two conditions, whose representative examples are the nonlocal adhesion system \eqref{eq:adh} and the aggregation--diffusion system \eqref{eq:aggdiff}, respectively:
\begin{enumerate}[label=\textup{(\Alph*)},ref=\textup{(\Alph*)}]
 \item\label{case:A}
 \textbf{Conditions at the saturation density.}
 \[
  \rho_0\le R\quad\text{a.e. in }\Omega,\qquad
  g_i(R)=0,\qquad r_i(R)\le 0\quad(i=1,2).
 \]
 \item\label{case:B}
 \textbf{Conditions at high densities.}
 $\KK_{ij}\in L^\infty(\Omega;\R^N)$.
 There exist constants $S>0$ and $d_i\ge 0$ such that
 \[
  s r_i(s)\le d_i(S-s)\qquad (s\ge 0,\ i=1,2).
 \]
 Set $G(s)=\max_{i=1,2}|g_i(s)|$.
 We also assume that there exists $\ell_*>0$ such that $G>0$ on $[\ell_*,\infty)$ and
 \begin{equation}\label{eq:tail}
  \int_{\ell_*}^\infty\left(\int_\ell^\infty\frac{p'(s)}{G(s)}\dd s\right)^N\dd\ell
  =\infty.
 \end{equation}
\end{enumerate}
In both cases, $r_i\equiv 0$ is allowed.
In \ref{case:B}, setting $d_i=0$ corresponds to $r_i\le 0$.
In the integral condition \eqref{eq:tail}, we also include the case in which the inner integral diverges.

Condition \eqref{eq:kernels} holds, for instance, whenever the distributional divergence $\Div\KK_{ij}$ is a finite signed measure.
The kernels $\KK_{ij}$ need not be gradient fields, and no relation is assumed between $\KK_{12}$ and $\KK_{21}$.
On the torus $\Omega$, condition \eqref{eq:kernels} is equivalent to requiring that the linear operator $w\mapsto\Div(\KK_{ij}*w)$ be bounded from $L^\infty(\Omega)$ into $L^1(\Omega)$.
Indeed, by Parseval's identity, \eqref{eq:kernels} implies boundedness on $L^2(\Omega)$, and since $|\Omega|<\infty$, boundedness from $L^\infty(\Omega)$ into $L^1(\Omega)$ follows.
Conversely, testing the operator on $w(x)=e^{\mathrm i\xi\cdot x}$ yields $\Div(\KK_{ij}*w)=\mathrm i\xi\cdot\widehat{\KK}_{ij}(\xi)\,w$, which implies \eqref{eq:kernels}.

We define the endpoint values of $p$ by one-sided limits and allow $p(0+)=-\infty$ at vacuum.
In case \ref{case:A}, the integrability condition in \ref{H:p} includes $b=R$, so $p(R)$ is finite. We do not require $p'(R)$ to exist or to be positive.

\subsection{Weak solutions and main results}

\begin{definition}\label{def:weak}
A pair $u=(u_1,u_2)$ is called a global weak solution to \eqref{eq:system} with initial data $u_{i,0}$ if, for every $T>0$,
\[
 u_i\in L^\infty(Q_T),\qquad u_i\ge 0\quad\text{a.e. in }Q_T,\qquad
 \Phi(\rho)\in L^2(0,T;H^1(\Omega)),
\]
and for every test function $\varphi\in C_c^\infty(\Omega\times[0,T))$ (smooth up to $t=0$ and vanishing near $t=T$),
\begin{equation}\label{eq:weak}
 \iint_{Q_T}u_i\dt{\varphi}+\int_\Omega u_{i,0}\varphi(\cdot,0)
 =\iint_{Q_T}\big(q_i\nabla\Phi(\rho)-u_i v_i\big)\cdot\nabla\varphi
 -\iint_{Q_T}f_i(u)\varphi,
 \quad i=1,2.
\end{equation}
Here $\rho=u_1+u_2$, and
\begin{equation}\label{eq:q}
 q_i=\ind_{\{\rho>0\}}\frac{u_i}{\rho},\qquad
 v_i=g_i(\rho)\Big(E_i+\sum_{j=1}^2\KK_{ij}*u_j\Big),\qquad
 f_i(u)=u_i r_i(\rho),
\end{equation}
where $\ind_A$ denotes the indicator function of a set $A$, and the quotient multiplied by $\ind_{\{\rho>0\}}$ is understood to be $0$ when $\rho=0$.
In case \ref{case:A}, we additionally require that $\rho\le R$ almost everywhere in $Q_T$ for every $T>0$.
\end{definition}

The diffusion potential $\Phi$ defined in \eqref{eq:phi} is continuous and strictly increasing.
When the densities are smooth and $\rho$ lies in the interior of the density interval, $\Phi'(\rho)=\rho p'(\rho)$ implies $u_i\nabla p(\rho)=q_i\nabla\Phi(\rho)$.
The expression $q_i\nabla\Phi(\rho)$ appearing in the weak formulation \eqref{eq:weak} remains well defined even when the pressure diverges at vacuum.

\begin{theorem}[Global existence of weak solutions and a uniform bound on the total density]\label{thm:existence}
Assume the common hypotheses \ref{H:fields}--\ref{H:reaction}, together with either \ref{case:A} or \ref{case:B}.
Then \eqref{eq:system} admits a global weak solution $u$ with initial data $u_{i,0}$.
The total density $\rho$ satisfies
\[
 \begin{array}{ll}
 \ref{case:A} & \rho\le R\quad\text{a.e. in }\Omega\times(0,\infty),\\[2pt]
 \ref{case:B} & \text{For some constant }\Lambda>0\text{ independent of time, }\rho\le\Lambda\quad\text{a.e. in }\Omega\times(0,\infty).
 \end{array}
\]
In both cases, for every $T>0$,
\begin{equation}\label{eq:reg}
 \begin{gathered}
 u_i\in C([0,T];L^2(\Omega)_{\mathrm w}),\qquad
 \rho\in C([0,T];L^r(\Omega))\quad(1\le r<\infty),\\
 \ind_{\{\rho>0\}}\frac{\nabla\Phi(\rho)}{\sqrt{\rho}}\in L^2(Q_T;\R^N).
 \end{gathered}
\end{equation}
Furthermore, if $p(0+)>-\infty$, then for every $T>0$,
\begin{equation}\label{eq:pressure}
 p(\rho)\in L^2(0,T;H^1(\Omega)),\qquad
 q_i\nabla\Phi(\rho)=u_i\nabla p(\rho)\quad\text{a.e. in }Q_T.
\end{equation}
\end{theorem}

Here $C([0,T];L^2(\Omega)_{\mathrm w})$ denotes the space of functions that are continuous from $[0,T]$ into $L^2(\Omega)$ equipped with the weak topology.

In spatial dimensions $N\ge 2$, examples of finite-time blowup are known for parabolic--elliptic Keller--Segel systems with linear diffusion as well as for those with degenerate diffusion~\cite{BCL,KX,Nagai}.
Case \ref{case:A} of Theorem~\ref{thm:existence} also allows singular kernels of Keller--Segel type $\KK_{ij}=a_{ij}\nabla K$, where $K$ is the periodic Green's function for $1-\Delta$.
Even for such kernels, density saturation yields a global weak solution preserving $\rho\le R$.
Without a saturation factor, the choice $g_i\equiv 1$ fails to satisfy the condition $g_i(R)=0$ in \ref{case:A}.
On the other hand, for $N\ge 2$, the gradient $\nabla K$ is unbounded near the origin.
Therefore, case \ref{case:B}, which requires $\KK_{ij}\in L^\infty(\Omega;\R^N)$, does not include Keller--Segel systems with singular kernels of the type appearing in the blowup examples cited above.
In case \ref{case:B}, the boundedness of $\KK_{ij}$ allows us to derive a uniform bound on the velocity fields $B_i[u]$ from an upper bound on the total mass.
This bound, combined with the integral condition \eqref{eq:tail}, is the key to establishing the uniform-in-time upper bound $\Lambda$ on the total density.

For any global weak solution, \eqref{eq:weak} implies $\dt{u_i}\in L^2(0,T;H^{-1}(\Omega))$.
Since $u_i\in L^\infty(Q_T)$, each $u_i$ admits a weakly continuous representative in $L^2(\Omega)$, and \eqref{eq:weak} yields $u_i(0)=u_{i,0}$.
Using test functions that depend only on time, we obtain the following mass identity for each component:
\[
 \int_\Omega u_i(t)=\int_\Omega u_{i,0}
    +\int_0^t\!\!\int_\Omega f_i(u)\qquad(t\ge 0,\ i=1,2).
\]
In particular, if $r_i\equiv 0$, then mass conservation holds for the $i$-th component.

For the total density, let $U(s)=\int_0^s\Phi(y)\dd y$.
Then, for every $t>0$, the following energy identity holds:
\[
 \int_\Omega U(\rho(t))+\iint_{Q_t}|\nabla\Phi(\rho)|^2
 =\int_\Omega U(\rho_0)
  +\sum_{i=1}^2\iint_{Q_t}
   \big(u_i v_i\cdot\nabla\Phi(\rho)+f_i(u)\Phi(\rho)\big).
\]
Indeed, since $q_1+q_2=\ind_{\{\rho>0\}}$ and $\nabla\Phi(\rho)=0$ almost everywhere on $\{\rho=0\}$, adding the weak form of the equations for the two components yields the equation \eqref{eq:totalintro} for the total density.
In case \ref{case:B} as well, Definition~\ref{def:weak} ensures that $\rho$ is bounded on each $Q_T$, so the time-difference and convexity argument used in the proof of Lemma~\ref{lem:energy} applies up to the initial time.

Suppose that the common hypotheses hold on the density interval $[0,R]$ and that $g_i(R)=0$ for both components.
Then the sign condition $r_i(R)\le 0$ in \ref{case:A} is necessary for a solution preserving $\rho\le R$ to exist for all nonnegative initial data satisfying $\rho_0\le R$.
Indeed, suppose that $r_i(R)>0$, and take initial data in which only the $i$-th component is present with constant density $R$ throughout $\Omega$.
From $0\le u_i\le R$ and the mass identity, we have $\nn{R-u_i(t)}_{L^1(\Omega)}=R|\Omega|-\int_\Omega u_i(t)\to 0$ as $t\downarrow 0$, and hence $\rho(t)\to R$ in $L^1(\Omega)$.
By the continuity of the growth rate, $\int_\Omega u_i(t)r_i(\rho(t))\to R r_i(R)|\Omega|>0$.
Applying the mass identity again shows that the mass of the $i$-th component would exceed $R|\Omega|$, a contradiction.

\medskip
\noindent\textbf{An example satisfying the conditions at the saturation density.}
In the nonlocal adhesion system \eqref{eq:adh}, if $K\in W^{1,1}(\Omega)$ satisfies $\sup_\xi|\xi|^2|\widehat K(\xi)|<\infty$, then $\KK_{ij}=a_{ij}\nabla K$ satisfies \eqref{eq:kernels}.
At the saturation density $R=1$, we have $g_i(1)=0$; if $\kappa_i\le 1$ for both species, then $r_i(1)\le 0$ as well.
Hence, for any nonnegative initial data satisfying $\rho_0\le 1$, case \ref{case:A} of Theorem~\ref{thm:existence} yields a global weak solution satisfying $\rho\le 1$, \eqref{eq:reg}, and \eqref{eq:pressure}.
There is no sign restriction on $a_{ij}$, and the same conclusion holds if the pressure is replaced by $p(s)=s^\gamma$ for any $\gamma>0$.

For example, given $c,r>0$, the periodized tent kernel
\[
 K(x)=\sum_{k\in\mathbb Z^N}K_0(x+2Lk),
\]
obtained from the tent kernel $K_0(x)=c(r-|x|)_+$ on $\R^N$, satisfies the condition above.
Indeed, for $N\ge 2$, $\Delta K_0$ is the sum of $-c(N-1)|x|^{-1}\ind_{B_r}\dd x$ and $c$ times the surface measure on $\partial B_r$, while for $N=1$, $\Delta K_0=c(\delta_{-r}-2\delta_0+\delta_r)$.
Therefore $\Delta K$ is a finite signed measure, and $|\xi|^2|\widehat K(\xi)|\le |\Delta K|(\Omega)$.

\medskip
\noindent\textbf{An example satisfying the conditions at high densities.}
Consider the aggregation--diffusion system \eqref{eq:aggdiff}, where $E_i=-\nabla V_i$ and $\KK_{ij}=-\nabla W_{ij}$ defined via weak gradients satisfy \ref{H:fields}, and assume additionally that $\nabla W_{ij}\in L^\infty(\Omega;\R^N)$.
Since $g_i\equiv 1$ and $r_i\equiv 0$, verifying \ref{case:B} reduces to checking the integral condition \eqref{eq:tail}.
The inner integral $\int_\ell^\infty s^{\alpha-2}\dd s$ diverges if $\alpha\ge 1$ and equals $\ell^{\alpha-1}/(1-\alpha)$ if $0<\alpha<1$.
Thus, for $\alpha>0$, condition \eqref{eq:tail} is equivalent to $\alpha\ge 1-1/N$.
Under this condition and \ref{H:init}, there exists a global weak solution satisfying $\rho\le\Lambda$.
This restriction on the exponent is used only to obtain a uniform-in-time upper bound on the total density and is not needed for identifying the pressure fluxes.

\section[Common-viscosity approximation]{Common-viscosity approximation and estimates for the total density}\label{sec:approx}

From this section through Section~\ref{sec:limit}, we prove case \ref{case:A} of Theorem~\ref{thm:existence}.
We first introduce an approximate system obtained by adding the same artificial viscosity to both components, and construct approximate solutions by an implicit time discretization that preserves $\rho\le R$.
We use $C$ for a positive constant that may change from line to line. Constants are independent of the approximation index $n$ unless a subscript indicates otherwise, as in $C_{n,T}$.

\subsection{The approximate problem}

Let $0<\eps_n\le 1$ satisfy $\eps_n\downarrow 0$.
By truncating $p'$ near the endpoints of $[0,R]$, we choose $p_n'\in C[0,R]$ satisfying $0\le p_n'\le p'$ on $(0,R)$.
On each compact subinterval $I\Subset(0,R)$, we set $p_n'=p'$ for all sufficiently large $n$, and we fix the constant of integration by $p_n(R)=p(R)$.
If $p'$ extends continuously to $[0,R]$, we may simply take $p_n=p$.
Define
\begin{equation}\label{eq:phin}
 \Phi_n(s)=\int_0^s y p_n'(y)\dd y+\eps_n s,\qquad
 U_n(s)=\int_0^s\Phi_n(y)\dd y.
\end{equation}
By \ref{H:p}, we have $\Phi_n\to\Phi$ and $U_n\to U$ uniformly on $[0,R]$.
We write $u_n=(u_{1,n},u_{2,n})$ for the approximate solution, and set $\rho_n=u_{1,n}+u_{2,n}$ and $v_{i,n}=g_i(\rho_n)B_i[u_n]$.
The approximate system with a common artificial viscosity is
\begin{equation}\label{eq:visc}
 \dt{u_{i,n}}+\Div J_{i,n}=f_i(u_n),\qquad
 J_{i,n}=u_{i,n}\big(v_{i,n}-\nabla p_n(\rho_n)\big)-\eps_n\nabla u_{i,n}.
\end{equation}
The pressure and viscosity terms in $J_{1,n}+J_{2,n}$ combine to give $-\rho_n\nabla p_n(\rho_n)-\eps_n\nabla\rho_n=-\nabla\Phi_n(\rho_n)$.
Therefore, the total density $\rho_n$ satisfies
\begin{equation}\label{eq:totaln}
 \dt{\rho_n}=\Div\Big(\nabla\Phi_n(\rho_n)-\sum_{i=1}^2 u_{i,n}v_{i,n}\Big)
             +\sum_{i=1}^2 f_i(u_n).
\end{equation}

\begin{lemma}\label{lem:approx}
For each $n$ and every $T>0$, there exists a solution to \eqref{eq:visc} with initial data $u_{i,0}$ such that
\[
 u_{i,n}\in L^2(0,T;H^1(\Omega))\cap H^1(0,T;H^{-1}(\Omega)),\qquad
 0\le u_{i,n}\le\rho_n\le R.
\]
Here \eqref{eq:visc} holds as an equality in $L^2(0,T;H^{-1}(\Omega))$, and the initial condition is imposed in the sense of $L^2(\Omega)$ traces.
\end{lemma}

\begin{proof}
Fix $n$, and choose a time step size $\tau>0$ such that $T/\tau\in\mathbb N$.

\medskip
\noindent\textbf{Step 1. Implicit time discretization and the linearized elliptic problem.}
Let $y_i\ge 0$ with $y_1+y_2\le R$ be the densities from the previous time step, starting with $y_i=u_{i,0}$ at the first step.
Given $b=(b_1,b_2)\in L^2(\Omega)^2$ satisfying $b_i\ge 0$ and $b_1+b_2\le R$, we freeze the coefficients and the growth terms at $b$ and solve the following linear elliptic equations successively for the total density $\sigma$ and each component $z_i$:
\begin{align}
 \frac{\sigma-y_1-y_2}{\tau}
  &=\Div\Big(\Phi_n'(b_1+b_2)\nabla\sigma
     -\sum_{i=1}^2 b_ig_i(b_1+b_2)B_i[b]\Big)+\sum_{i=1}^2 f_i(b),\label{eq:stepT}\\
 \frac{z_i-y_i}{\tau}
  &=\Div\big(\eps_n\nabla z_i+b_ip_n'(b_1+b_2)\nabla\sigma
                       -b_ig_i(b_1+b_2)B_i[b]\big)+f_i(b).
                                                        \label{eq:stepi}
\end{align}
Since $\Phi_n'\ge\eps_n>0$, each equation is uniformly elliptic and admits a unique weak solution $\sigma,z_i\in H^1(\Omega)$ by the Lax--Milgram theorem.
Subtracting \eqref{eq:stepT} from the sum of \eqref{eq:stepi} over $i=1,2$ gives $(\tau^{-1}-\eps_n\Delta)(z_1+z_2-\sigma)=0$, and hence $\sigma=z_1+z_2$.

\medskip
\noindent\textbf{Step 2. Solvability via Schauder's fixed point theorem.}
We take the positive part of each $z_i$ and rescale both components proportionally whenever their sum exceeds $R$.
The resulting map
\[
 b\longmapsto
 \frac{R\big((z_1)_+,(z_2)_+\big)}{\max\{R,(z_1)_++(z_2)_+\}}
\]
maps the closed convex set of admissible functions $b$ into itself.
Testing \eqref{eq:stepT} against $\sigma$ and then testing \eqref{eq:stepi} against $z_i$, we find that the $H^1(\Omega)$ norms of $\sigma$ and $z_i$ are bounded independently of $b$.
By the Rellich--Kondrachov compact embedding theorem, the image of the map $b\mapsto z$ is relatively compact in $L^2(\Omega)^2$.
Moreover, if $b$ converges strongly in $L^2(\Omega)^2$, then $B_i[b]$ and $f_i(b)$ also converge strongly in $L^2$.
Since the coefficients are uniformly bounded and converge almost everywhere along a subsequence while the gradients converge weakly in $L^2$, we can pass to the limit in both equations.
By the uniqueness of solutions to the linear equations, the map $b\mapsto z$ is continuous.
Since the composition of taking positive parts with the proportional rescaling above is also continuous on $L^2(\Omega)^2$, a fixed point exists by Schauder's fixed point theorem.

\medskip
\noindent\textbf{Step 3. Preservation of nonnegativity and the saturation bound.}
At a fixed point, whenever $z_i<0$ we have $b_i=0$ and therefore $f_i(b)=0$.
Testing \eqref{eq:stepi} against $\min\{z_i,0\}$ and using $y_i\ge 0$ yields $z_i\ge 0$.
Similarly, whenever $\sigma=z_1+z_2>R$ we have $b_1+b_2=R$, so \ref{case:A} implies $g_i(R)=0$ and $f_i(b)=b_i r_i(R)\le 0$.
Testing \eqref{eq:stepT} against $(\sigma-R)_+$ and using $y_1+y_2\le R$ gives $\sigma\le R$.
Thus $b_i=z_i$ at the fixed point, and integrating \eqref{eq:stepi} over $\Omega$ yields $\int_\Omega z_i=\int_\Omega y_i+\tau\int_\Omega f_i(z)$.

\medskip
\noindent\textbf{Step 4. Estimates independent of $\tau$ and passage to the limit as $\tau\to 0$.}
For each component density, let $z_i^\tau$ denote the piecewise constant interpolant taking the right endpoint value on each time subinterval, let $\widetilde z_i^\tau$ denote the piecewise linear interpolant, and set $\sigma^\tau=z_1^\tau+z_2^\tau$.
At every time step, $|f_i(z)|\le R\nn{r_i}_{L^\infty(0,R)}$.
Testing \eqref{eq:stepT} against $\sigma$ and summing over all time steps bounds the $L^2(Q_T)$ norm of $\nabla\sigma^\tau$ independently of $\tau$.
Next, we test \eqref{eq:stepi} against $z_i$ and sum over all time steps in the same way.
Since the time derivative of $\widetilde z_i^\tau$ coincides with the left-hand side of \eqref{eq:stepi} on each subinterval, we obtain
\[
 \nn{z_i^\tau}_{L^2(0,T;H^1)}
 +\nn{\dt{\widetilde z_i^\tau}}_{L^2(0,T;H^{-1})}\le C_{n,T}.
\]
The distance between the two interpolants in $L^2(0,T;H^{-1}(\Omega))$ is at most $C_{n,T}\tau$.
For $0<h<T$ and $0<t<T-h$, set $\Delta_h w(t)=w(t+h)-w(t)$.
By the bound on $\dt{\widetilde z_i^\tau}$ and the triangle inequality,
\[
 \nn{\Delta_h z_i^\tau}_{L^2(0,T-h;H^{-1})}\le C_{n,T}(h+\tau).
\]
By interpolation between $H^1(\Omega)$ and $H^{-1}(\Omega)$, this gives $\nn{\Delta_h z_i^\tau}_{L^2(Q_{T-h})}\le C_{n,T}(h+\tau)^{1/2}$.
For any sequence $\tau_j\to 0$, the time differences $\Delta_h z_i^{\tau_j}$ tend to zero in $L^2(Q_{T-h})$ uniformly in $j$ as $h\downarrow 0$.
Indeed, the estimate controls the tail of the sequence, and continuity of translations in $L^2$ handles the finitely many remaining terms.
Differences under spatial translations are controlled by the uniform gradient bound.
Simon's compactness theorem~\cite{Simon} therefore yields a subsequence along which $z_i^\tau\to u_{i,n}$ strongly in $L^2(Q_T)$ and almost everywhere as $\tau\to 0$.
Consequently, the piecewise constant interpolant $\sigma^\tau$ of the total density converges to $\rho_n$ in the same sense, and $\nabla\sigma^\tau\rightharpoonup\nabla\rho_n$ weakly in $L^2(Q_T)$.
Because $n$ is fixed, $z_i^\tau p_n'(\sigma^\tau)$ is uniformly bounded and converges almost everywhere.
Multiplying any $L^2$ test function by this coefficient yields strong convergence in $L^2$, so the pressure flux in \eqref{eq:stepi} converges weakly to $u_{i,n}\nabla p_n(\rho_n)$.
The advective fluxes and growth terms converge strongly in $L^2(Q_T)$.
Moreover, $\widetilde z_i^\tau\rightharpoonup u_{i,n}$ weakly in $H^1(0,T;H^{-1}(\Omega))$, which preserves the initial condition $u_{i,n}(0)=u_{i,0}$.
Therefore $u_{i,n}$ satisfies \eqref{eq:visc}.
\end{proof}

\subsection{Viscosity-independent estimates}

From $\rho_n\le R$ and \eqref{eq:kernels}, the divergence $\Div(\KK_{ij}*u_{j,n})$ is uniformly bounded in $L^\infty(0,T;L^2(\Omega))$.
Using $|\Omega|<\infty$ together with \ref{H:fields}, \ref{H:g}, and \ref{H:reaction}, we obtain
\begin{equation}\label{eq:driftbound}
 \nn{B_i[u_n]}_{L^\infty(Q_T)}+
 \nn{\Div B_i[u_n]}_{L^\infty(0,T;L^1)}\le C,\qquad
 |u_{i,n}v_{i,n}|+|f_i(u_n)|\le C\rho_n.
\end{equation}
Testing \eqref{eq:totaln} against $\Phi_n(\rho_n)$ yields the energy identity
\begin{equation}\label{eq:energy}
 \begin{aligned}
 &\int_\Omega U_n(\rho_n(t))+\int_0^t\!\!\int_\Omega|\nabla\Phi_n(\rho_n)|^2\\
 &\quad=\int_\Omega U_n(\rho_0)+\sum_{i=1}^2\int_0^t\!\!\int_\Omega
  \big(u_{i,n}v_{i,n}\cdot\nabla\Phi_n(\rho_n)+f_i(u_n)\Phi_n(\rho_n)\big).
 \end{aligned}
\end{equation}
Since $\Phi_n(\rho_n)$ is uniformly bounded, \eqref{eq:driftbound} and Young's inequality imply $\nn{\nabla\Phi_n(\rho_n)}_{L^2(Q_T)}\le C_T$.
Because $u_{i,n}p_n'(\rho_n)\le\Phi_n'(\rho_n)$, we have $|u_{i,n}\nabla p_n(\rho_n)|\le|\nabla\Phi_n(\rho_n)|$.
Testing \eqref{eq:visc} against $\eps_n u_{i,n}$ and applying Young's inequality, we obtain
\begin{equation}\label{eq:timebd}
 \eps_n\nn{\nabla u_{i,n}}_{L^2(Q_T)}+
 \nn{J_{i,n}}_{L^2(Q_T)}+
 \nn{\dt{u_{i,n}}}_{L^2(0,T;H^{-1})}\le C_T.
\end{equation}
For each fixed $n$, the regularity in Lemma~\ref{lem:approx} guarantees a representative in $C([0,T];L^2(\Omega))$, and the testing procedures above are justified by taking Steklov averages in time.

So far we have controlled $\rho_n\nabla p_n(\rho_n)$.
To obtain sharper bounds on the pressure gradient near vacuum, we test \eqref{eq:totaln} against $F_n'(\rho_n)$, where $F_n(R)=F_n'(R)=0$ and we consider two choices of $F_n''$:
\[
 F_n''(s)=p_n'(s)\qquad\text{or}\qquad
 F_n''(s)=\frac{p_n'(s)^2}{\Phi_n'(s)}
         =\frac{p_n'(s)^2}{\eps_n+s p_n'(s)}\quad\big(p(0+)>-\infty\big).
\]
In the second choice, the viscosity coefficient $\eps_n$ remains in the denominator, so $F_n''$ is continuous at the origin even if $p_n'(0)>0$.

In either case, for all $0\le s\le R$,
\[
 \max\{F_n(s),s|F_n'(s)|\}\le\int_0^R y F_n''(y)\dd y
 \le\begin{cases}
  \Phi(R) & \big(F_n''=p_n'\big),\\
  p(R)-p(0+) & \big(F_n''=(p_n')^2/\Phi_n'\big),
 \end{cases}
\]
where we used $p_n'\le p'$ and $y p_n'(y)\le\Phi_n'(y)$.
Hence, by \eqref{eq:driftbound}, the product of the growth term and $F_n'(\rho_n)$ is uniformly bounded.
Moreover, $s^2 F_n''(s)/\Phi_n'(s)$ is bounded above by $s$ and by $1$, respectively.
Setting $s=\rho_n$ and estimating the advection term via Young's inequality as
\[
 C s F_n''(s)|\nabla\rho_n|
 \le \tfrac12\Phi_n'(s)F_n''(s)|\nabla\rho_n|^2+C,
\]
we arrive at
\begin{equation}\label{eq:ptest}
 \int_\Omega F_n(\rho_n(T))
 +\frac12\iint_{Q_T}\Phi_n'(\rho_n)F_n''(\rho_n)|\nabla\rho_n|^2
 \le \int_\Omega F_n(\rho_0)+C|Q_T|.
\end{equation}
Since $\Phi_n' F_n''\ge s(p_n')^2$ in the first choice and $\Phi_n' F_n''=(p_n')^2$ in the second, it follows that
\begin{equation}\label{eq:preg}
 \nn{\sqrt{\rho_n}\nabla p_n(\rho_n)}_{L^2(Q_T)}\le C_T,\qquad
 \nn{\nabla p_n(\rho_n)}_{L^2(Q_T)}\le C_T\quad\big(p(0+)>-\infty\big).
\end{equation}

\subsection{Strong convergence of the total density and the advective velocities}

First, for $0<h<T$, we estimate the time difference $\Delta_h[\Phi_n(\rho_n)]$.
By the monotonicity of $\Phi_n$ together with \eqref{eq:energy} and \eqref{eq:timebd},
\[
 \begin{aligned}
 0&\le\int_0^{T-h}\!\!\int_\Omega\Delta_h\rho_n\,\Delta_h[\Phi_n(\rho_n)]\\
 &\le \nn{\Delta_h\rho_n}_{L^2(0,T-h;H^{-1})}
      \nn{\Delta_h[\Phi_n(\rho_n)]}_{L^2(0,T-h;H^1)}\le C_T h.
 \end{aligned}
\]
Because the sequence $\{\Phi_n\}$ converges uniformly, it is equicontinuous.
Therefore, for any $\delta>0$, there exists $c_\delta>0$ such that $|\Delta_h[\Phi_n(\rho_n)]|\ge\delta$ implies $|\Delta_h\rho_n|\ge c_\delta$.
The measure of the set where $|\Delta_h[\Phi_n(\rho_n)]|\ge\delta$ is thus at most $C_T h/(\delta c_\delta)$.
Since $\Phi_n(\rho_n)$ is uniformly bounded, $\Delta_h[\Phi_n(\rho_n)]\to 0$ in $L^2(Q_{T-h})$ as $h\downarrow 0$, uniformly in $n$.
Differences under spatial translations are also controlled by the gradient estimate from \eqref{eq:energy}.
By the Fr\'echet--Kolmogorov compactness theorem, $\{\Phi_n(\rho_n)\}$ is relatively compact in $L^2(Q_T)$.
Since $\Phi_n\to\Phi$ uniformly and the inverse function $\Phi^{-1}$ is continuous, passing to a subsequence gives
\begin{equation}\label{eq:compact}
 \begin{aligned}
 \Phi_n(\rho_n)&\to \Phi(\rho),\qquad \rho_n\to\rho
       &&\text{in }L^2(Q_T)\text{ and a.e.},\\
 \nabla\Phi_n(\rho_n)&\rightharpoonup\nabla\Phi(\rho) &&\text{in }L^2(Q_T),\\
 u_{i,n}&\rightharpoonup^* u_i &&\text{in }L^\infty(Q_T).
 \end{aligned}
\end{equation}

By \eqref{eq:timebd}, the spatial Fourier coefficient of $u_{i,n}$ at each fixed frequency is bounded in $H^1(0,T)$ uniformly in $n$.
Using the compact embedding of $H^1(0,T)$ into $C([0,T])$ and a diagonal argument, we extract a common subsequence along which every mode converges uniformly in time.
Since trigonometric polynomials are dense in $L^1(\Omega)$ and $u_{i,n}$ is uniformly bounded, we obtain a representative of $u_i$ such that, for every $\psi\in L^1(\Omega)$,
\begin{equation}\label{eq:weakunif}
 \sup_{0\le t\le T}\left|\int_\Omega (u_{i,n}(t)-u_i(t))\psi\right|\to 0.
\end{equation}
In particular, $u_i\in C([0,T];L^2(\Omega)_{\mathrm w})$ and $u_i(0)=u_{i,0}$.

By the uniform boundedness of $u_{i,n}-u_i$ and approximation by finitely many test functions, the convergence in \eqref{eq:weakunif} is uniform as $\psi$ ranges over any compact subset of $L^1(\Omega)$.
For any $K\in L^1(\Omega)$, the image of $x\mapsto K(x-\cdot)$ is compact in $L^1(\Omega)$ by the continuity of translations, so
\[
 \sup_{0\le t\le T}\nn{K*(u_{i,n}(t)-u_i(t))}_{L^\infty(\Omega)}\to 0.
\]
Applying this componentwise to the kernels $\KK_{ij}$ of the velocity fields yields strong convergence $B_i[u_n]\to B_i[u]$ in $L^\infty(Q_T)$.
Furthermore, by the continuity of $g_i$ and $r_i$ and the almost everywhere convergence of $\rho_n$, we obtain strong convergence $v_{i,n}\to v_i$ and $r_i(\rho_n)\to r_i(\rho)$ in $L^r(Q_T)$ for every $1\le r<\infty$.
Combining these strong convergences with the weak-$*$ convergence of $u_{i,n}$ and passing to the limit in \eqref{eq:totaln}, we obtain
\begin{equation}\label{eq:total}
 \begin{gathered}
 u_{i,n}v_{i,n}\rightharpoonup^* u_i v_i,\qquad
 f_i(u_n)\rightharpoonup^* f_i(u)\qquad\text{in }L^\infty(Q_T),\\
 \dt{\rho}=\Div\Big(\nabla\Phi(\rho)-\sum_{i=1}^2 u_i v_i\Big)+\sum_{i=1}^2 f_i(u).
 \end{gathered}
\end{equation}
By \eqref{eq:weakunif}, the initial condition $\rho(0)=\rho_0$ is satisfied.

\section[Total density energy and composition]{Energy of the total density and the equation for\\ the composition}\label{sec:local}

To analyze the gradient of the diffusion potential, for which only weak convergence is available in \eqref{eq:compact}, we first compare the energies of the approximate solutions and the limit.
We then derive the equation for the composition away from vacuum and saturation.

\subsection{Local energy comparison}

We denote the difference of the diffusion potential gradients and the relative advective velocity of the two components by
\[
 Z_n=\nabla\Phi_n(\rho_n)-\nabla\Phi(\rho),\qquad a=v_1-v_2.
\]
In this section, we write $\nn{\cdot}_2$ for the $L^2(Q_T)$ norm.

\begin{lemma}\label{lem:energy}
For every real-valued function $\chi\in C_c^\infty(Q_T)$,
\begin{equation}\label{eq:localenergy}
 \nn{\chi Z_n}_2^2
 =\iint_{Q_T}\chi^2 Z_n\cdot a u_{1,n}+o(1),
\end{equation}
where $o(1)$ denotes a remainder tending to $0$ as $n\to\infty$ for fixed $\chi$.
Moreover, $\rho\in C([0,T];L^r(\Omega))$ holds for all $1\le r<\infty$, and the limit equation \eqref{eq:total} satisfies the energy identity obtained by dropping the index $n$ from \eqref{eq:energy}.
\end{lemma}

\begin{proof}
\textbf{The localized energy identity and derivation of \eqref{eq:localenergy}.}
In the limit, the spatial gradient of $\rho$ need not belong to $L^2$, so the chain rule cannot be applied directly.
Instead, we use the inequality
\[
 \Phi(\rho(t))\Delta_h\rho(t)\le\Delta_h U(\rho(t))
                 \le \Phi(\rho(t+h))\Delta_h\rho(t)
\]
for $h>0$, which follows from $U'=\Phi$ and the convexity of $U$.
Given a nonnegative function $\zeta\in C_c^\infty(Q_T)$, choose an open interval $I\Subset(0,T)$ such that $\operatorname{supp}\zeta\subset\Omega\times I$.
For sufficiently small $h>0$, we multiply the inequality above by $\zeta/h$ and integrate over $\Omega\times I$.
As $h\downarrow 0$, the time difference quotient $\Delta_h\rho/h$ converges strongly to $\dt{\rho}$ in $L^2(I;H^{-1}(\Omega))$, while $\zeta\Phi(\rho(t+h))$ converges strongly to $\zeta\Phi(\rho(t))$ in $L^2(I;H^1(\Omega))$.
Hence
\[
 \int_0^T\ip{\dt{\rho}}{\zeta \Phi(\rho)}\dd t=-\iint_{Q_T} U(\rho)\dt{\zeta}.
\]
By linearity, this identity holds for any $\zeta\in C_c^\infty(Q_T)$.
Testing \eqref{eq:total} against $\zeta\Phi(\rho)$ therefore gives
\begin{equation}\label{eq:localized}
 \begin{aligned}
 &\iint_{Q_T}\zeta\Big(\nabla\Phi(\rho)-\sum_{i=1}^2 u_i v_i\Big)\cdot\nabla\Phi(\rho)\\
 &\qquad =\iint_{Q_T} U(\rho)\dt{\zeta}
   +\sum_{i=1}^2\iint_{Q_T}\zeta\Phi(\rho) f_i(u)\\
 &\qquad\quad -\iint_{Q_T}\Phi(\rho)\Big(\nabla\Phi(\rho)-\sum_{i=1}^2 u_i v_i\Big)\cdot\nabla\zeta.
 \end{aligned}
\end{equation}
The same identity holds at the approximate level.
We set $\zeta=\chi^2$ and subtract the two identities.
The difference between the right-hand sides tends to $0$ by \eqref{eq:compact} and \eqref{eq:total}.
For the growth terms, we use the strong convergence of $\Phi_n(\rho_n)$ and the weak-$*$ convergence of $f_i(u_n)$.
Substituting $\nabla\Phi_n(\rho_n)=\nabla\Phi(\rho)+Z_n$ into the left-hand side and using $Z_n\rightharpoonup 0$, we obtain
\[
 \nn{\chi Z_n}_2^2
 =\iint_{Q_T}\chi^2 Z_n\cdot\big(\rho_n v_{2,n}+u_{1,n}(v_{1,n}-v_{2,n})\big)+o(1).
\]
Since $\rho_n v_{2,n}$ converges strongly in $L^2$, its inner product with $Z_n$ tends to $0$.
In the remaining term, the boundedness of $u_{1,n}$ and the strong convergence of $v_{i,n}$ allow us to replace the velocity difference $v_{1,n}-v_{2,n}$ by $a$.
This yields \eqref{eq:localenergy}.

\medskip
\noindent\textbf{The global energy identity and strong continuity in time of the total density.}
Choosing $\zeta$ in \eqref{eq:localized} to depend only on time shows that $t\mapsto\int_\Omega U(\rho(t))$ has an absolutely continuous representative.
We now verify that, at every time $t\in[0,T]$, this representative coincides with the integral computed from the weakly continuous representative of $\rho$ obtained in \eqref{eq:weakunif}.
Let $I_h\subset[0,T]$ be an interval of length $h$ with one endpoint at $t$.
By convexity, for almost every $s\in I_h$,
\[
 \int_\Omega[U(\rho(s))-U(\rho(t))]
 \le \ip{\rho(s)-\rho(t)}{\Phi(\rho(s))}.
\]
The average of the absolute value of the right-hand side over $I_h$ is at most the product of $\|\dt{\rho}\|_{L^2(I_h;H^{-1})}$ and $\|\Phi(\rho)\|_{L^2(I_h;H^1)}$, which tends to $0$ as $h\downarrow 0$.
Averaging the inequality above over $I_h$ and letting $h\downarrow 0$, we deduce that the value of the absolutely continuous representative at time $t$ is at most $\int_\Omega U(\rho(t))$.
For the reverse inequality, choose a sequence of times $s\to t$ at which the two values coincide.
The weak continuity of $\rho$ and the weak lower semicontinuity of the convex functional $\rho\mapsto\int_\Omega U(\rho)$ then give the desired inequality.
Thus the global energy identity holds up to the initial time.
Since $U$ is strictly convex, for any $\delta>0$, the quantity $U(s)-U(y)-\Phi(y)(s-y)$ has a positive lower bound whenever $s,y\in[0,R]$ and $|s-y|\ge\delta$.
Combining the continuity of the energy with the weak continuity of $\rho$ shows that $\rho$ is continuous in time with respect to convergence in measure.
By the $L^\infty$ bound on $\rho$, it follows that $\rho$ is strongly continuous in $L^r(\Omega)$ for every $1\le r<\infty$.
\end{proof}

\subsection{Localization away from vacuum and saturation}

To derive the equation for the composition, we need $\rho_n$ to stay uniformly bounded away from vacuum and to remain inside a density range where $g_i$ is Lipschitz continuous.
We therefore establish uniform upper and lower bounds on the approximate total density near points where $0<\rho<R$.

\begin{lemma}\label{lem:cylinder}
Almost every space-time point where $0<\rho<R$ belongs to an open cylinder $Q\Subset Q_T$ on which there exists $\delta>0$ such that, for all sufficiently large $n$,
\begin{equation}\label{eq:positive}
 \delta\le\rho_n\le R-\delta\quad\text{a.e. in }Q,\qquad
 \nn{\nabla\rho_n}_{L^2(Q)}\le C_\delta.
\end{equation}
\end{lemma}

\begin{proof}
Let $(x_0,t_0)$ be a parabolic Lebesgue point of $\rho$ with value $s_0\in(0,R)$, and choose $\delta>0$ such that $2\delta<s_0<R-2\delta$.
Using De Giorgi iteration, we show that if the relative measure of the set where $\rho_n<2\delta$ or $\rho_n>R-2\delta$ in a parabolic cylinder is sufficiently small, then $\delta\le\rho_n\le R-\delta$ holds on the cylinder of half the radius.

\medskip
\noindent\textbf{Step 1. Parabolic scaling and the local energy inequality.}
For any level $\ell\in[\delta,2\delta]\cup[R-2\delta,R-\delta]$ and any $s\in[0,R]$ with $s\ne\ell$, we have
\[
 0<c_\delta\le\frac{\Phi_n(s)-\Phi_n(\ell)}{s-\ell}\le C_\delta
\]
uniformly for all sufficiently large $n$.
Indeed, near $\ell$ this follows from the upper and lower bounds on $\Phi_n'$, while away from $\ell$ it follows from the strict monotonicity of $\Phi$ and the uniform convergence $\Phi_n\to\Phi$.

Choose $0<r<\min\{1,L\}$ sufficiently small and consider, in local coordinates, the parabolic cylinder
\[
 B_r(x_0)\times(t_0-7r^2/8,t_0+r^2/8)\Subset Q_T.
\]
With this choice of upper time endpoint, $(x_0,t_0)$ remains in the interior even after the radius is halved.
Under the parabolic rescaling that maps this cylinder onto $B_1(0)\times(-1,0)$, the advective flux in \eqref{eq:totaln} becomes $r\sum_{i=1}^2 u_{i,n}v_{i,n}$ and the growth term becomes $r^2\sum_{i=1}^2 f_i(u_n)$.
For the lower and upper bounds, respectively, we set
\[
 w=\begin{cases}
  (\Phi_n(\ell)-\Phi_n(\rho_n))_+ & \big(\delta\le\ell\le 2\delta\big),\\
  (\Phi_n(\rho_n)-\Phi_n(\ell))_+ & \big(R-2\delta\le\ell\le R-\delta\big).
 \end{cases}
\]
The set $\{w>0\}$ coincides with the sublevel set $\{\rho_n<\ell\}$ in the first case and with the superlevel set $\{\rho_n>\ell\}$ in the second case.
Let $0\le\zeta\le 1$ be a smooth cutoff function vanishing on the parabolic boundary (consisting of the bottom face and the lateral boundary), and test the equation for the total density against $-w\zeta^2$ in the lower case and against $w\zeta^2$ in the upper case.
The antiderivative arising from the time derivative vanishes on $\{w=0\}$, and on $\{w>0\}$ the bounds on the difference quotient of $\Phi_n$ give
\[
 \frac{c_\delta}{2C_\delta^2}w^2
 \le \int_\ell^{\rho_n}\big(\Phi_n(y)-\Phi_n(\ell)\big)\dd y
 \le \frac{C_\delta}{2c_\delta^2}w^2.
\]
By the boundedness of $w$ and \eqref{eq:driftbound}, the integral of the growth term has absolute value at most $C|\{w>0\}|$.
Absorbing the spatial gradient cross terms into the left-hand side via Young's inequality, we obtain the Caccioppoli-type local energy inequality
\begin{equation}\label{eq:dg}
 \su_t\int (w\zeta)^2+\iint|\nabla(w\zeta)|^2
 \le C\iint_{\{w>0\}}\Big(1+|\nabla\zeta|^2+\Big|\zeta\dt{\zeta}\Big|\Big).
\end{equation}
Here spatial integration is taken over $B_1(0)$, the essential supremum and integration in time are taken over $(-1,0)$, and the constant $C$ is independent of $n$ and $r$.

\medskip
\noindent\textbf{Step 2. Measure estimates for sublevel and superlevel sets by De Giorgi iteration.}
For $j=0,1,\ldots$, set $R_j=1/2+2^{-j-1}$ and $\mathcal C_j=B_{R_j}(0)\times(-R_j^2,0)$.
We take levels $\delta(1+2^{-j})$ for the lower bound and $R-\delta(1+2^{-j})$ for the upper bound, and denote by $\nu_j$ the measure of the set $\{w>0\}$ inside $\mathcal C_j$ in each case.
Choose a cutoff function $\zeta$ that vanishes on the parabolic boundary of $\mathcal C_j$, equals $1$ on $\mathcal C_{j+1}$, and satisfies $|\nabla\zeta|^2+|\dt{\zeta}|\le C 4^j$.
Then the right-hand side of \eqref{eq:dg} on $\mathcal C_j$ is at most $C 4^j\nu_j$.
Since consecutive levels differ by $\delta 2^{-j-1}$, the function $w$ at step $j$ is at least $c_\delta\delta 2^{-j-1}$ on the set defining $\nu_{j+1}$.
Applying the Gagliardo--Nirenberg inequality on $B_{R_j}(0)$ and integrating in time over $(-R_j^2,0)$,
\[
 \iint|w\zeta|^{2+4/N}
 \le C_N\left(\su_t\int|w\zeta|^2\right)^{2/N}
                 \iint|\nabla(w\zeta)|^2,
\]
we deduce that $\nu_{j+1}\le C C_0^j\nu_j^{1+2/N}$, where $C,C_0>1$ depend only on the problem data and $\delta$, and are independent of $n$ and $r$.
By induction,
\[
 \nu_0\le C^{-N/2}C_0^{-N^2/4}
 \quad\Longrightarrow\quad
 \nu_j\le\nu_0 C_0^{-jN/2}\longrightarrow 0.
\]

\medskip
\noindent\textbf{Step 3. Verification at parabolic Lebesgue points and the gradient estimate.}
The average of $|\rho-s_0|$ over the initial cylinder tends to $0$ as $r\downarrow 0$, since this cylinder is contained in $B_r(x_0)\times(t_0-r^2,t_0+r^2)$ and has half its volume.
Since $2\delta<s_0<R-2\delta$, Chebyshev's inequality and \eqref{eq:compact} allow us to make the initial measure $\nu_0$ in the rescaled cylinder smaller than the threshold above in both iterations.
We first fix $r$ sufficiently small and then take $n$ sufficiently large.
Returning to the original coordinates, we obtain $\delta\le\rho_n\le R-\delta$ almost everywhere on the cylinder of radius $r/2$.
Because $\Phi_n'$ has a uniform positive lower bound on this density range, $\nabla\Phi_n(\rho_n)=\Phi_n'(\rho_n)\nabla\rho_n$ and \eqref{eq:energy} imply the $L^2$ gradient bound in \eqref{eq:positive}.
\end{proof}

\subsection{The equation satisfied by \texorpdfstring{$\rho_n h(q_n)$}{rho\_n h(q\_n)}}

Fix a cylinder $Q$ given by Lemma~\ref{lem:cylinder}, and consider sufficiently large $n$ for which \eqref{eq:positive} holds.
On $Q$, we set $q_n=u_{1,n}/\rho_n$ for the composition of the first component and $a_n=v_{1,n}-v_{2,n}$ for the relative advective velocity.
Since $s\mapsto s g_i(s)$ is Lipschitz continuous on $[\delta,R-\delta]$, applying the product rule for the divergence to $\rho_n g_i(\rho_n)B_i[u_n]$ and using \eqref{eq:driftbound} and \eqref{eq:positive} yields
\begin{equation}\label{eq:div}
 \nn{\Div(\rho_n a_n)}_{L^1(Q)}\le C_\delta.
\end{equation}
To justify this product rule, fix $n$ and mollify $\rho_n g_i(\rho_n)$ inside $Q$ with a nonnegative mollifier.
On every cylinder $D\times I\Subset Q$, the mollified functions are uniformly bounded, converge almost everywhere to the original function, and converge strongly in $L^2(I;H^1(D))$.
We can therefore pass to the limit using Lebesgue's dominated convergence theorem for the term involving $\Div B_i[u_n]$ and the boundedness of $B_i[u_n]$ for the gradient term.

\begin{lemma}\label{lem:entropy}
For any real-valued function $h\in C^2[0,1]$, set $E_{h,n}=\rho_n h(q_n)$ and define
\[
 \mathcal Q_h(z)=z(1-z)h'(z)+(2z-1)h(z)-2\int_0^z h(y)\dd y\qquad (0\le z\le 1).
\]
Then the following equation holds in the sense of distributions in $Q$:
\begin{equation}\label{eq:balances}
 \begin{aligned}
 \dt{E_{h,n}}+\Div F_{h,n}&=S_{h,n},\\
 F_{h,n}&=E_{h,n}v_{1,n}-h(q_n)\big(\nabla\Phi_n(\rho_n)+\rho_n q_n a_n\big)\\
        &\quad +2\rho_n a_n\int_0^{q_n} h(y)\dd y
                         -\eps_n\rho_n h'(q_n)\nabla q_n,\\
 S_{h,n}&=-\mathcal Q_h(q_n)\Div(\rho_n a_n)
                    -\eps_n\rho_n h''(q_n)|\nabla q_n|^2\\
        &\quad +\big(h(q_n)-q_n h'(q_n)\big)\sum_{i=1}^2 f_i(u_n)+h'(q_n)f_1(u_n).
 \end{aligned}
\end{equation}
For each fixed $h$, the source term $S_{h,n}$ is uniformly bounded in $L^1_{\loc}(Q)$, the flux $F_{h,n}$ is uniformly bounded in $L^2_{\loc}(Q)$, and the last term of $F_{h,n}$ converges to $0$ in $L^2_{\loc}(Q)$.
\end{lemma}

\begin{proof}
\textbf{Step 1. Algebraic derivation of the equation for the composition.}
Subtracting $q_n$ times the total flux from the flux of the first component cancels the common pressure term.
Indeed, from \eqref{eq:visc},
\[
 \begin{aligned}
 J_{1,n}+J_{2,n}
   &=\rho_n\big(v_{1,n}-(1-q_n)a_n\big)-\nabla\Phi_n(\rho_n),\\
 J_{1,n}-q_n(J_{1,n}+J_{2,n})
   &=\rho_n q_n(1-q_n)a_n-\eps_n\rho_n\nabla q_n.
 \end{aligned}
\]
The partial derivatives of $\rho_n h(u_{1,n}/\rho_n)$ with respect to $\rho_n$ and $u_{1,n}$ are $h(q_n)-q_n h'(q_n)$ and $h'(q_n)$, respectively.
Multiplying the equation for the total density by $h(q_n)-q_n h'(q_n)$ and the equation for the first component by $h'(q_n)$, adding them, and moving the growth terms to the left-hand side, we obtain
\[
 \begin{aligned}
 &\dt{E_{h,n}}+\Div\Big(h(q_n)(J_{1,n}+J_{2,n})
   +h'(q_n)\big[J_{1,n}-q_n(J_{1,n}+J_{2,n})\big]\Big)\\
 &\qquad -\big(h(q_n)-q_n h'(q_n)\big)\sum_{i=1}^2 f_i(u_n)-h'(q_n)f_1(u_n)\\
 &\qquad = h''(q_n)\nabla q_n\cdot\big[J_{1,n}-q_n(J_{1,n}+J_{2,n})\big]\\
 &\qquad = \rho_n a_n\cdot\nabla\mathcal Q_h(q_n)
                  -\eps_n\rho_n h''(q_n)|\nabla q_n|^2,
 \end{aligned}
\]
where the last equality uses $\mathcal Q_h'(z)=z(1-z)h''(z)$.
For fixed $n$, $\mathcal Q_h(q_n)$ is bounded and $\nabla\mathcal Q_h(q_n)\in L^2(Q)$, so the same mollification argument as above justifies applying the product rule to the first term on the right-hand side.
Moving $\Div(\rho_n a_n\mathcal Q_h(q_n))$ to the left-hand side eliminates $h'(q_n)$ from the coefficient of $\rho_n a_n$ in the flux:
\[
 -(1-q_n)h(q_n)+q_n(1-q_n)h'(q_n)-\mathcal Q_h(q_n)
 =-q_n h(q_n)+2\int_0^{q_n} h(y)\dd y,
\]
which gives \eqref{eq:balances}.
Note that the coefficient of $h'(q_n)$ in the growth terms is
\[
 f_1(u_n)-q_n\sum_{i=1}^2 f_i(u_n)
 =\rho_n q_n(1-q_n)\big(r_1(\rho_n)-r_2(\rho_n)\big),
\]
which vanishes when the two growth rates are equal.

\medskip
\noindent\textbf{Step 2. Justification of the chain rule by mollification.}
To justify this chain rule, fix $n$ and mollify the component densities, fluxes, and growth terms in space and time using a nonnegative mollifier.
On every cylinder compactly contained in $Q$, the mollified densities still lie in the closed convex set $\{u_i\ge 0,\ \delta\le u_1+u_2\le R-\delta\}$.
Extending $\rho h(u_1/\rho)$ as a $C^2$ function to a neighborhood of this closed convex set, we apply the chain rule and pass to the limit in the mollification using the strong $L^2$ convergence of the gradients, fluxes, and growth terms.

\medskip
\noindent\textbf{Step 3. A dissipation estimate for the composition and uniform boundedness.}
For $h(z)=z(1-z)$, the second term of $S_{h,n}$ becomes $2\eps_n\rho_n|\nabla q_n|^2$.
Let $\zeta\in C_c^\infty(Q)$ be a nonnegative cutoff function, and test \eqref{eq:balances} against $\zeta^2$.
By \eqref{eq:driftbound}, the contribution of the growth terms is uniformly bounded.
Since $\mathcal Q_h(q_n)$ is uniformly bounded, all other terms not involving $\nabla q_n$ are uniformly controlled by \eqref{eq:energy} and \eqref{eq:div}.
The remaining viscous flux term has absolute value at most $\iint\eps_n\rho_n\zeta^2|\nabla q_n|^2+C\iint\eps_n\rho_n|\nabla\zeta|^2$, and therefore
\begin{equation}\label{eq:qdiss}
 \iint_Q\eps_n\rho_n\zeta^2|\nabla q_n|^2\le C_\zeta.
\end{equation}
For general $h\in C^2[0,1]$, estimates \eqref{eq:div} and \eqref{eq:qdiss} yield a local $L^1$ upper bound on the source term $S_{h,n}$ and an $O(\sqrt{\eps_n})$ estimate for the local $L^2$ norm of the viscous flux.
\end{proof}

\section[Identification of pressure fluxes]{Identification of the individual pressure fluxes}\label{sec:identification}

By Lemma~\ref{lem:energy}, $\nn{\chi Z_n}_{L^2(Q_T)}^2$ equals the inner product of $\chi Z_n$ with $\chi a u_{1,n}$ up to an $o(1)$ error.
Since the difference between $\chi Z_n$ and the gradient field $\nabla\{\chi(\Phi_n(\rho_n)-\Phi(\rho))\}$ converges to $0$ in $L^2$, estimating this inner product only requires studying the part of $\chi a u_{1,n}$ that projects onto gradient fields.
We estimate this gradient component by taking an antisymmetric combination of the equations for two choices of $h$.

\subsection{A local flux identification lemma}

\begin{lemma}[Flux identification]\label{lem:main}
Let $Q\Subset Q_T$ be an open cylinder.
Suppose that $\rho_n\ge 0$ is uniformly bounded in $L^\infty(Q)$ and $\rho_n\to\rho$ in $L^2(Q)$, and that $q_n$ is a measurable function on $Q$ satisfying $0\le q_n\le 1$ almost everywhere.
Suppose further that real-valued functions $\eta_n$ converge strongly to $0$ in $L^2(Q)$, and that their weak spatial gradients $Z_n=\nabla\eta_n$ converge weakly to $0$ in $L^2(Q;\R^N)$.
Let $a\in L^\infty(Q;\R^N)$ and $H\in L^2(Q;\R^N)$, and assume the following two conditions:
\begin{enumerate}
 \item For every real-valued function $\chi\in C_c^\infty(Q)$,
 \begin{equation}\label{eq:inputenergy}
 \nn{\chi Z_n}_{L^2(Q)}^2=\iint_Q\chi^2 Z_n\cdot a\rho_n q_n+o(1).
 \end{equation}
 \item For every real-valued function $h\in C^2[0,1]$, the quantity $E_{h,n}=\rho_n h(q_n)$ satisfies the equation $\dt{E_{h,n}}+\Div F_{h,n}=S_{h,n}$ in the sense of distributions in $Q$, where the source term $S_{h,n}$ is uniformly bounded in $L^1_{\loc}(Q)$ and the flux $F_{h,n}$ takes the form
 \begin{equation}\label{eq:inputflux}
 F_{h,n}=H E_{h,n}-h(q_n)(Z_n+a\rho_n q_n)
       +2a\rho_n\int_0^{q_n} h(y)\dd y+o_{L^2_{\loc}(Q)}(1).
 \end{equation}
\end{enumerate}
Here the remainders in \eqref{eq:inputenergy} and \eqref{eq:inputflux} vanish as $n\to\infty$ for each fixed $\chi$ and each fixed $h$, respectively.
Then $Z_n\to 0$ strongly in $L^2_{\loc}(Q)$.
\end{lemma}

Before proving Lemma~\ref{lem:main}, we verify that the approximate solutions from the previous section satisfy its assumptions.
On a cylinder $Q$ given by Lemma~\ref{lem:cylinder}, set
\begin{equation}\label{eq:common}
 \eta_n=\Phi_n(\rho_n)-\Phi(\rho),\qquad H=v_1-\frac{\nabla\Phi(\rho)}{\rho}.
\end{equation}
Since $\rho_n q_n=u_{1,n}$, condition \eqref{eq:inputenergy} coincides with \eqref{eq:localenergy}.
Although Lemma~\ref{lem:main} itself does not require a positive lower bound on the density, here $\rho\ge\delta$ guarantees $H\in L^2(Q;\R^N)$.
When $-h(q_n)\nabla\Phi_n(\rho_n)$ in \eqref{eq:balances} is replaced by $-h(q_n)Z_n-E_{h,n}\nabla\Phi(\rho)/\rho$, the error converges to $0$ in $L^2(Q)$ because $\rho_n/\rho$ is uniformly bounded and converges to $1$ almost everywhere.
Combining this with the strong convergence of $v_{i,n}$ and \eqref{eq:qdiss} gives \eqref{eq:inputflux}.
The growth terms enter \eqref{eq:balances} only through the source term $S_{h,n}$ and are uniformly bounded for each fixed $h$.

\subsection{Regularization of the projection onto gradient fields}

Fix a real-valued cutoff function $\chi\in C_c^\infty(Q)$.
We extend all quantities multiplied by the cutoff function, as well as $q_n$, by zero outside $Q$ to $Q_T$.
Throughout this section, we write $\nn{\cdot}_p$ for the $L^p(Q_T)$ norm and $(\,\cdot\,,\,\cdot\,)$ for the real $L^2(Q_T)$ inner product, using the same notation for vector-valued functions.
Since $Z_n=\nabla\eta_n$ and $\eta_n\to 0$ in $L^2(Q)$, the difference between $\chi Z_n$ and the gradient field $\nabla(\chi\eta_n)$ converges to $0$ in $L^2(Q_T;\R^N)$.
To retain this gradient component while eliminating strongly convergent terms, we regularize the orthogonal projection onto gradient fields in $L^2(\Omega;\R^N)$. At each time, we set
\[
 \pr_\lambda w=-\nabla(\lambda^2-\Delta)^{-1}\Div w,\qquad \lambda>0.
\]
From its spatial Fourier symbol, for every $b\in L^2(0,T;H^1(\Omega))$ we obtain
\begin{equation}\label{eq:operators}
 \widehat{\pr_\lambda}(\xi)=\frac{\xi\otimes\xi}{\lambda^2+|\xi|^2},
 \qquad 0\le\pr_\lambda\le I,\qquad
 \nn{(I-\pr_\lambda)\nabla b}_2\le\frac{\lambda}{2}\nn b_2.
\end{equation}
Thus $\pr_\lambda$ is a nonnegative self-adjoint contraction, and each of its matrix entries is self-adjoint.
Since the Fourier symbol converges to $0$ at each mode as $\lambda\to\infty$, we have $\pr_\lambda w\to 0$ in $L^2$ as $\lambda\to\infty$ for every fixed $w\in L^2(Q_T;\R^N)$.

For the equation of $E_{h,n}$, we use the operator $T_{\lambda,j}=-(\lambda^2-\Delta)^{-1}\partial_{x_j}$ ($j=1,\ldots,N$) acting on scalar functions.
This operator is skew-adjoint on $L^2(\Omega)$.
Denoting by $e_j$ the $j$-th coordinate unit vector, for every $b\in L^\infty(Q_T)$ we have
\begin{equation}\label{eq:T}
 \nabla T_{\lambda,j}b=\pr_\lambda(e_j b),\qquad
 \nn{T_{\lambda,j}b}_\infty\le C\lambda^{-1}\nn b_\infty.
\end{equation}
Furthermore, for any real-valued function $b\in C^\infty(\Omega\times[0,T])$ and any $w\in L^2(Q_T;\R^N)$, the following commutator estimate holds:
\begin{equation}\label{eq:comm}
 \nn{\pr_\lambda(bw)-b\pr_\lambda w}_2
 \le C\lambda^{-1}\nn{\nabla b}_\infty\nn w_2.
\end{equation}

Both estimates follow simultaneously from the Gaussian kernel representation.
Indeed, $(\lambda^2-\Delta)^{-1}=\int_0^\infty e^{-\lambda^2 s}e^{s\Delta}\dd s$, and the action of the heat semigroup $e^{s\Delta}$ is given by the convolution on $\R^N$ of the periodic extension of a function with the Gaussian kernel $\Gamma_s$.
In \eqref{eq:T} the kernel $\nabla\Gamma_s$ appears, while in \eqref{eq:comm} the second derivative $\nabla^2\Gamma_s(y)$ is multiplied by $b(x-y,t)-b(x,t)$.
Hence both inequalities follow from
\[
 \int_{\R^N}\big(|\nabla\Gamma_s(y)|+|y|\,|\nabla^2\Gamma_s(y)|\big)\dd y
 \le C s^{-1/2}
\]
and $\int_0^\infty e^{-\lambda^2 s}s^{-1/2}\dd s=\sqrt{\pi}/\lambda$.
For \eqref{eq:comm}, we compute first for smooth $w$ and conclude by density in $L^2$.

\subsection{Combining two equations}

Since $\eta_n\to 0$ in $L^2(Q)$, we choose $\lambda_n\to\infty$ sufficiently slowly so that $\lambda_n\nn{\eta_n}_{L^2(Q)}\to 0$.
Applying $\pr_{\lambda_n}$ to the flux associated with the relative advective velocity, we set $V_{h,n}=\pr_{\lambda_n}(\chi a E_{h,n})$.
In the next lemma, we combine two equations antisymmetrically and eliminate the contribution of the common velocity field $H$.

\begin{lemma}\label{lem:pair}
Under the assumptions of Lemma~\ref{lem:main}, for any real-valued functions $h,l\in C^2[0,1]$,
\begin{equation}\label{eq:pair}
 \big(\chi(F_{h,n}-H E_{h,n}),V_{l,n}\big)
 -\big(\chi(F_{l,n}-H E_{l,n}),V_{h,n}\big)\longrightarrow 0.
\end{equation}
\end{lemma}

\begin{proof}
\textbf{Estimate of the difference between the two inner products.}
We first show that, for the fluxes $F_{h,n}$ and $F_{l,n}$,
\begin{equation}\label{eq:pairraw}
 (\chi F_{h,n},V_{l,n})-(\chi F_{l,n},V_{h,n})\longrightarrow 0.
\end{equation}
This step uses only the two equations together with the local uniform boundedness of the densities, fluxes, and source terms in $L^\infty$, $L^2$, and $L^1$, respectively.
It does not use the flux representation \eqref{eq:inputflux}, and requires only that $\lambda_n\to\infty$.

Fix the two equations and consider first the case where the vector field $a$ entering $V_{h,n}$ and $V_{l,n}$ belongs to $C_c^\infty(Q;\R^N)$.
For each $j=1,\ldots,N$, we differentiate
\[
 \int_\Omega \chi E_{h,n}\,T_{\lambda_n,j}(a_j\chi E_{l,n})
\]
with respect to time and integrate over $(0,T)$.
The boundary terms vanish because $\chi$ is zero near both time endpoints.
Using the skew-adjointness of $T_{\lambda_n,j}$ and the two equations, we obtain
\[
 \big(\chi F_{h,n},\pr_{\lambda_n}(e_j a_j\chi E_{l,n})\big)
 -\big(a_j\chi F_{l,n},\pr_{\lambda_n}(e_j\chi E_{h,n})\big)
 =O(\lambda_n^{-1}).
\]
Indeed, the sources and the terms involving derivatives of $\chi$ and $a_j\chi$ are uniformly bounded in $L^1$, while the factors multiplying them have $L^\infty$ norm $O(\lambda_n^{-1})$ by \eqref{eq:T}.

To justify this calculation for fixed $n$, we mollify the two equations in space in a neighborhood of $\operatorname{supp}\chi$ and multiply them by $\chi$ and $a_j\chi$, respectively.
After extension by zero, the cutoff densities belong to $W^{1,1}(0,T;L^2(\Omega))$, so the product rule in time applies.
Because the time derivatives vanish outside $\operatorname{supp}\chi$, even though $T_{\lambda_n,j}$ is nonlocal, it suffices to use the equations on $\operatorname{supp}\chi$.
As the mollification radius tends to zero, both factors in the flux inner products converge strongly in $L^2$.
Furthermore, the source terms converge strongly in $L^1$, while the factors multiplying them are uniformly bounded and converge strongly in $L^2$; approximating the source terms by bounded functions shows that the integrals of these products also converge.

Moving $a_j$ inside the operator in the second term via the commutator estimate \eqref{eq:comm} and summing over $j$ yields \eqref{eq:pairraw}.
For a general $a\in L^\infty(Q;\R^N)$, since $\chi E_{h,n}$ and $\chi E_{l,n}$ are uniformly bounded, approximating $a$ in $L^2(Q)$ by smooth functions and using the contraction property of $\pr_{\lambda_n}$ gives the same conclusion.

\medskip
\noindent\textbf{Cancellation of the common advection term.}
If $H,a\in C_c^\infty(Q;\R^N)$, then \eqref{eq:comm} implies
\[
 (\chi H E_{h,n},V_{l,n})
 =\sum_{i,j=1}^N\big(\chi E_{h,n},
       (\pr_{\lambda_n})_{ij}(H_i a_j\chi E_{l,n})\big)+o(1).
\]
By the self-adjointness of each matrix entry $(\pr_{\lambda_n})_{ij}$ and \eqref{eq:comm}, interchanging $h$ and $l$ changes the right-hand side by only $o(1)$.
In the general case, we approximate first $H$ and then $a$ in $L^2(Q)$ by smooth functions.
Hence the difference of the common advection terms also converges to $0$, and \eqref{eq:pair} follows from \eqref{eq:pairraw}.
\end{proof}

\subsection{Derivation of a differential inequality using sine and cosine}

\begin{proof}[Proof of Lemma~\ref{lem:main}]
\textbf{Bounding the energy error by the quadratic form $D_n$.}
First, applying $\pr_{\lambda_n}$ to the flux $\chi a\rho_n q_n$ on the right-hand side of \eqref{eq:inputenergy} changes its inner product with $\chi Z_n$ by only $o(1)$.
Indeed, since $\chi Z_n=\nabla(\chi\eta_n)-\eta_n\nabla\chi$, estimate \eqref{eq:operators} gives
\[
 \nn{(I-\pr_{\lambda_n})(\chi Z_n)}_2
 \le \frac{\lambda_n}{2}\nn{\chi\eta_n}_2+\nn{\eta_n\nabla\chi}_2\longrightarrow 0.
\]
By the self-adjointness of $\pr_{\lambda_n}$, we obtain $(\chi Z_n,\pr_{\lambda_n}(\chi a\rho_n q_n))=\nn{\chi Z_n}_2^2+o(1)$.
Since $0\le\pr_{\lambda_n}\le I$, it follows that
\begin{equation}\label{eq:D}
 D_n:=\big(\chi a\rho_n q_n,\pr_{\lambda_n}(\chi a\rho_n q_n)\big)
 \ge\nn{\pr_{\lambda_n}(\chi a\rho_n q_n)}_2^2
 \ge\nn{\chi Z_n}_2^2+o(1),
\end{equation}
where the last inequality follows by expanding $\nn{\chi Z_n-\pr_{\lambda_n}(\chi a\rho_n q_n)}_2^2\ge 0$.
Thus it suffices to prove that $D_n\to 0$.

\medskip
\noindent\textbf{Multiplication by the composition variable and differentiation with respect to the frequency parameter.}
Both $q_n h(q_n)$ and $\int_0^{q_n} h(y)\dd y$ appear in \eqref{eq:inputflux}.
Choosing $h(z)=\sin(kz)$ and $h(z)=\cos(kz)$ expresses the former as a derivative with respect to $k$, while the latter produces the same sine and cosine functions.
Here $k>0$ is a frequency parameter associated with the composition and is independent of the spatial Fourier variable $\xi$.
We use the subscripts $\sin$ and $\cos$ for these two choices. Then \eqref{eq:inputflux} becomes
\begin{equation}\label{eq:trig}
 \begin{aligned}
 F_{\sin,n}-H E_{\sin,n}
 &=-\sin(kq_n)(Z_n+a\rho_n q_n)
    -\frac{2}{k}a\rho_n\big(\cos(kq_n)-1\big)+o(1),\\
 F_{\cos,n}-H E_{\cos,n}
 &=-\cos(kq_n)(Z_n+a\rho_n q_n)
    +\frac{2}{k}a\rho_n\sin(kq_n)+o(1),
 \end{aligned}
\end{equation}
where the remainders converge to $0$ in $L^2_{\loc}(Q)$ for each fixed $k>0$.

Matching the two terms with coefficient $2/k$, we introduce the nonnegative quantity
\begin{equation}\label{eq:Y}
 \begin{aligned}
 Y_n(k)={}&\big(\chi a\rho_n\sin(kq_n),V_{\sin,n}\big)\\
          &+\big(\chi a\rho_n(\cos(kq_n)-1),V_{\cos-1,n}\big),
 \end{aligned}
\end{equation}
where $V_{\cos-1,n}$ corresponds to $h(z)=\cos(kz)-1$.
Subtracting $1$ from the cosine ensures that both terms vanish at $k=0$.
Since $\pr_{\lambda_n}$ is self-adjoint, differentiating the first and second factors in each inner product gives equal contributions, so
\[
 \frac12 Y_n'(k)
 =\big(\chi a\rho_n q_n,\cos(kq_n)V_{\sin,n}-\sin(kq_n)V_{\cos-1,n}\big).
\]

On the other hand, because $\chi a\rho_n$ converges strongly in $L^2$,
\[
 V_{\cos,n}-V_{\cos-1,n}=\pr_{\lambda_n}(\chi a\rho_n)\longrightarrow 0
 \quad\text{in }L^2.
\]
We therefore apply \eqref{eq:pair} with $h(z)=\sin(kz)$ and $l(z)=\cos(kz)$, replacing $V_{\cos,n}$ in the first inner product by $V_{\cos-1,n}$ while keeping the cosine unchanged in the flux of the second inner product.
After we substitute \eqref{eq:trig} into this identity, the terms involving $a\rho_n q_n$ sum to $Y_n'(k)/2$, and the terms with coefficient $2/k$ sum to $-2Y_n(k)/k$.
Hence
\begin{equation}\label{eq:ode}
 \frac12 Y_n'(k)-\frac{2}{k}Y_n(k)
 =\big(\chi Z_n,\sin(kq_n)V_{\cos-1,n}-\cos(kq_n)V_{\sin,n}\big)+o(1).
\end{equation}
We estimate the two terms on the right-hand side together.
By $\sin^2(kq_n)+\cos^2(kq_n)=1$ and $0\le\pr_{\lambda_n}\le I$,
\[
 \nn{\sin(kq_n)V_{\cos-1,n}-\cos(kq_n)V_{\sin,n}}_2^2
 \le \nn{V_{\cos-1,n}}_2^2+\nn{V_{\sin,n}}_2^2\le Y_n(k).
\]
This yields the following differential inequality for each $k>0$:
\begin{equation}\label{eq:key}
 \left|Y_n'(k)-\frac{4}{k}Y_n(k)\right|
 \le 2\nn{\chi Z_n}_2\sqrt{Y_n(k)}+o(1).
\end{equation}

\medskip
\noindent\textbf{The quadratic coefficient at the origin and an upper bound valid at all frequencies.}
Since $\sin(kq_n)=kq_n+O(k^3)$ and $\cos(kq_n)-1=O(k^2)$, the quadratic coefficient of \eqref{eq:Y} at the origin is precisely $D_n$ from \eqref{eq:D}.
From $0\le q_n\le 1$ and the contraction property of $\pr_{\lambda_n}$, the following bounds hold uniformly in $n$:
\[
 Y_n(k)=D_n k^2+O(k^4)\quad (0<k\le 1),\qquad
 0\le Y_n(k)\le 4\nn{\chi a\rho_n}_2^2\le C_\chi\quad(k>0).
\]

Next, we show that for each $k>0$, the limit inferior of $Y_n(k)-D_n k^2$ as $n\to\infty$ is nonnegative.
From \eqref{eq:key}, we have $kY_n'-4Y_n\ge -2k\nn{\chi Z_n}_2\sqrt{Y_n}+o(1)$.
Adding $Y_n+k^2 D_n$ to both sides and completing the square gives
\begin{equation}\label{eq:square}
 \begin{aligned}
 k^4\frac{\mathrm d}{\mathrm dk}\left(\frac{Y_n(k)-D_n k^2}{k^3}\right)
 &= kY_n'(k)-4Y_n(k)+Y_n(k)+k^2 D_n\\
 &\ge\big(\sqrt{Y_n(k)}-k\nn{\chi Z_n}_2\big)^2
       +k^2\big(D_n-\nn{\chi Z_n}_2^2\big)+o(1).
 \end{aligned}
\end{equation}
By \eqref{eq:D}, the limit inferior of the left-hand side is nonnegative for each $k>0$.

Because the convergence of the remainder is known only pointwise in $k$, we fix $0<k_-<k_+$ and apply Fatou's lemma to the derivative obtained by dividing the left-hand side of \eqref{eq:square} by $k^4$.
Indeed, $Y_n$ and $D_n$ are uniformly bounded, and so is $Y_n'$ by its formula and $0\le q_n\le 1$.
Thus this derivative has a uniform lower bound on $[k_-,k_+]$, and Fatou's lemma yields
\[
 \liminf_{n\to\infty}
 \left[\frac{Y_n(k_+)-D_n k_+^2}{k_+^3}
      -\frac{Y_n(k_-)-D_n k_-^2}{k_-^3}\right]\ge 0.
\]
By the expansion at the origin, the second term is $O(k_-)$ uniformly in $n$.
Letting $k_-\downarrow 0$, we obtain $\liminf_{n\to\infty}(Y_n(k_+)-D_n k_+^2)\ge 0$ for every $k_+>0$.
Combining this with the uniform bound on $Y_n$ over all frequencies gives
\[
 0\le\limsup_{n\to\infty}\nn{\chi Z_n}_2^2
 \le\limsup_{n\to\infty}D_n\le\frac{C_\chi}{k_+^2}.
\]
Finally, letting $k_+\to\infty$ shows that $\chi Z_n\to 0$ in $L^2$.
Since $\chi\in C_c^\infty(Q)$ is arbitrary, we conclude that $Z_n\to 0$ in $L^2_{\loc}(Q)$.
\end{proof}

When applying Lemma~\ref{lem:main} to \eqref{eq:balances}, if the two growth rates differ, a term containing $h'$ remains in the source term.
For the sine and cosine choices, the resulting integral in the proof of Lemma~\ref{lem:pair} is $O((1+k)/\lambda_n)$ by \eqref{eq:T}, and hence vanishes as $n\to\infty$ for each fixed $k$.

\section[Limits of the pressure fluxes]{Limits of the pressure fluxes and convergence of the individual component densities}\label{sec:limit}

\subsection{Strong convergence including the vacuum and saturation sets}

\begin{proof}[Proof of Theorem~\ref{thm:existence}, case \ref{case:A}]
Construct the $n$-th approximation on $[0,n]$, and successively for $T=1,2,\ldots$ extract subsequences along which the convergences of Section~\ref{sec:approx} hold.
Working along the resulting diagonal subsequence, we may argue on $Q_{T+1}$ for any $T>0$.

\medskip
\noindent\textbf{Exclusion of concentration at vacuum and saturation.}
Let $O$ be the union of all cylinders given by Lemma~\ref{lem:cylinder}.
On each cylinder, defining $\eta_n$ and $H$ as in \eqref{eq:common} and applying Lemma~\ref{lem:main}, we obtain $Z_n\to 0$ in $L^2_{\loc}(O)$.
Outside $O$, the limit total density is almost everywhere either at vacuum or at saturation.
At vacuum we have $\rho=0$, while at saturation $g_i(R)=0$ implies $a=0$; hence $\rho a=0$ almost everywhere outside $O$.
We use this property to rule out concentration of $|Z_n|^2$.
Indeed, for any $\chi\in C_c^\infty(Q_T)$, identity \eqref{eq:localenergy} yields
\begin{equation}\label{eq:concentration}
 \limsup_n\nn{\chi Z_n}_{L^2(Q_T)}^2\le\limsup_n\nn{\chi a u_{1,n}}_{L^2(Q_T)}^2
   \le \iint_{Q_T}\chi^2\rho^2|a|^2,
\end{equation}
where we used the Cauchy--Schwarz inequality, $u_{1,n}\le\rho_n$, and \eqref{eq:compact}.
Choose cutoff functions $\zeta_j\in C_c^\infty(O)$ satisfying $0\le\zeta_j\le 1$ and $\zeta_j\to\ind_O$.
For each fixed $j$, we have $\chi\zeta_j Z_n\to 0$ in $L^2(Q_T)$.
On the other hand, applying \eqref{eq:concentration} to $\chi(1-\zeta_j)$ gives a right-hand side that converges to $0$ as $j\to\infty$.
Therefore $Z_n\to 0$ in $L^2_{\loc}(Q_T)$.

\medskip
\noindent\textbf{Strong convergence up to the initial time.}
By the local strong convergence in $Q_{T+1}$, we have $Z_n\to 0$ in $L^2(\Omega\times(\tau,T))$ for every $0<\tau<T$.
To examine possible concentration of $|Z_n|^2$ at the initial time, take a cutoff function $\zeta\in C_c^\infty(\Omega\times[0,T+1))$.
Since $\nn{Z_n}_{L^1(Q_\tau)}\le |Q_\tau|^{1/2}\nn{Z_n}_{L^2(Q_T)}\le C_T\sqrt{\tau}$, combining this with strong convergence on the portion of $\operatorname{supp}\zeta$ where $t\ge\tau$ gives $\zeta Z_n\to 0$ in $L^1(Q_{T+1})$.

As in Lemma~\ref{lem:energy}, we compare the localized energies of the approximate solutions and the limit.
We first multiply $\zeta$ by an auxiliary cutoff that vanishes near $t=0$.
By the strong continuity of $\rho$ in time, removing this cutoff adds the initial term $\int_\Omega\zeta(\cdot,0)U(\rho_0)$ to the right-hand side of \eqref{eq:localized}.
For each fixed $n$, we remove the auxiliary cutoff in the same way for the approximate solution.
We then subtract the two identities.
The integral $\iint_{Q_{T+1}}\zeta Z_n\cdot a u_{1,n}$ tends to $0$ because $\zeta Z_n\to 0$ in $L^1(Q_{T+1})$ and $a u_{1,n}$ is uniformly bounded.
Together with \eqref{eq:compact} and \eqref{eq:total}, this gives
\begin{equation}\label{eq:initialenergy}
 \iint_{Q_{T+1}}\zeta|Z_n|^2
 =\int_\Omega\zeta(\cdot,0)\big[U_n(\rho_n(0))-U(\rho_0)\big]+o(1).
\end{equation}

Since the initial data are fixed, $\rho_n(0)=\rho_0$.
Because $U_n\to U$ uniformly, choosing a nonnegative time cutoff function $\zeta$ in \eqref{eq:initialenergy} that equals $1$ on $[0,T]$ yields $Z_n\to 0$ in $L^2(Q_T)$.
Moreover, removing the diffusion due to artificial viscosity yields the same strong limit:
\begin{equation}\label{eq:strong}
 \nabla\Phi_n(\rho_n)\longrightarrow\nabla\Phi(\rho),\qquad
 \rho_n\nabla p_n(\rho_n)\longrightarrow\nabla\Phi(\rho)
       \quad\text{in }L^2(Q_T;\R^N).
\end{equation}
Indeed, in the identity
\[
 \nabla\Phi_n(\rho_n)-\rho_n\nabla p_n(\rho_n)=\eps_n\nabla\rho_n
   =\frac{\eps_n}{\eps_n+\rho_n p_n'(\rho_n)}\nabla\Phi_n(\rho_n),
\]
the prefactor on the right-hand side lies between $0$ and $1$ and converges to $0$ almost everywhere where $0<\rho<R$.
Furthermore, since the weak gradient of a Sobolev function vanishes almost everywhere on each level set, we have $\nabla\Phi(\rho)=0$ almost everywhere on $\{\rho=0\}\cup\{\rho=R\}$.
Replacing $\nabla\Phi_n(\rho_n)$ on the right-hand side by its strong limit $\nabla\Phi(\rho)$ and applying the dominated convergence theorem yields \eqref{eq:strong}.

\medskip
\noindent\textbf{Passage to the limit in the equation for each component.}
Define the component fractions $q_{i,n}$ of the approximate solution according to \eqref{eq:q}.
From $0\le q_{i,n}\le 1$, $\rho_n q_{i,n}=u_{i,n}$, and \eqref{eq:compact}, any weak-$*$ limit of $q_{i,n}$ in $L^\infty(Q_T)$ coincides with $q_i$ on $\{\rho>0\}$.
Since $\nabla\Phi(\rho)=0$ almost everywhere on the vacuum set, \eqref{eq:strong} implies
\begin{equation}\label{eq:individual}
 u_{i,n}\nabla p_n(\rho_n)=q_{i,n}\rho_n\nabla p_n(\rho_n)
        \rightharpoonup q_i\nabla\Phi(\rho)\quad\text{in }L^2(Q_T;\R^N).
\end{equation}
In addition, $\sqrt{\rho_n}\nabla p_n(\rho_n)$ is uniformly bounded in $L^2(Q_T)$ by \eqref{eq:preg}.
Multiplying a weak limit along a subsequence by $\sqrt{\rho}$ gives $\nabla\Phi(\rho)$ by \eqref{eq:strong}, which yields the weighted estimate in \eqref{eq:reg}.
If $p(0+)$ is finite, then $p_n\to p$ uniformly; hence the second bound in \eqref{eq:preg} and \eqref{eq:strong} yield $p(\rho)\in L^2(0,T;H^1(\Omega))$ and $\nabla\Phi(\rho)=\rho\nabla p(\rho)$, establishing \eqref{eq:pressure}.

For the advective fluxes and growth terms, we pass to the limit using \eqref{eq:total}.
By \eqref{eq:timebd}, the viscous flux $\eps_n\nabla u_{i,n}$ is bounded in $L^2(Q_T)$ and converges to $0$ in the sense of distributions.
Passing to the limit in the equation for each component thus gives the weak formulation \eqref{eq:weak}, including the initial term.
Since this holds for every $T>0$, we obtain a global weak solution.
\end{proof}

\subsection{Constraints on oscillations in the composition}

Because the total density converges strongly, oscillations of the two components cancel when summed.
To examine the oscillations of the individual components, we denote by $\pr=\nabla\Delta^{-1}\Div$ the orthogonal projection of vector fields in $L^2(\Omega;\R^N)$ onto gradient fields at each time.
Here $\Delta^{-1}\Div w$ denotes the function $\phi\in H^1(\Omega)$ with zero spatial mean satisfying $\Delta\phi=\Div w$ in the weak sense.
In particular, the Fourier symbol of $\pr$ at the zero mode is $0$.

\begin{proposition}\label{prop:projection}
Along the subsequence constructed in the proof of Theorem~\ref{thm:existence}, case \ref{case:A}, we have, for every $T>0$,
\begin{equation}\label{eq:proj}
 \pr\big(a(u_{1,n}-u_1)\big)\longrightarrow 0
 \quad\text{in }L^2(Q_T;\R^N).
\end{equation}
Furthermore, when $N=1$, for every $1\le r<\infty$,
\[
 u_{i,n}\to u_i\quad\text{in }L^r\big(Q_T\cap(\{\rho=0\}\cup\{v_1\ne v_2\})\big).
\]
\end{proposition}

\begin{proof}
Write the total flux as
\[
 J_{1,n}+J_{2,n}
 =a u_{1,n}+\rho_n v_{2,n}-\nabla\Phi_n(\rho_n)
   +u_{1,n}(v_{1,n}-v_{2,n}-a).
\]
By \eqref{eq:compact}, the strong convergence of the advective velocities, and \eqref{eq:strong}, the sum of all terms on the right-hand side except the first converges strongly in $L^2(Q_T)$.
We therefore combine the equations for the total density $\rho_n$ and the first component $u_{1,n}$ to study the projection of $a u_{1,n}$ onto gradient fields.

Let $\chi\in C_c^\infty(0,T)$ be a time cutoff function and take $\lambda_n\to\infty$.
Below, inner products are taken in $L^2(Q_T;\R^N)$.
Because both equations hold on all of $Q_T$, the bounds \eqref{eq:driftbound} and \eqref{eq:timebd} allow us to repeat the derivation of \eqref{eq:pairraw} from the proof of Lemma~\ref{lem:pair}.
This yields
\[
 \big(\chi(J_{1,n}+J_{2,n}),\pr_{\lambda_n}(\chi a u_{1,n})\big)
 -\big(\chi J_{1,n},\pr_{\lambda_n}(\chi a\rho_n)\big)\to 0.
\]
Since $\pr_{\lambda_n}$ maps strongly convergent sequences to $0$, the second inner product tends to $0$.
In the first inner product, self-adjointness and the decomposition above imply
\[
 \nn{\pr_{\lambda_n}(\chi a u_{1,n})}_{L^2(Q_T)}^2
 \le\big(\chi a u_{1,n},\pr_{\lambda_n}(\chi a u_{1,n})\big)\to 0.
\]
We also have $\pr_{\lambda_n}(\chi a u_1)\to 0$ in $L^2(Q_T)$.

Finally, we pass from $\pr_{\lambda_n}$ back to $\pr$.
For fixed $\lambda$, estimate \eqref{eq:operators} shows that the Fourier symbol of $\pr-\pr_\lambda$ tends to $0$ at high frequencies.
Meanwhile, each spatial Fourier coefficient of $\chi a(u_{1,n}-u_1)$ converges to $0$ in $L^2(0,T)$: at almost every time, we test \eqref{eq:weakunif} against the product of each component of $\chi a$ with the corresponding Fourier basis function, and then apply the dominated convergence theorem in time.
Splitting the sum into finitely many modes and the tail gives
\[
 (\pr-\pr_\lambda)\big(\chi a(u_{1,n}-u_1)\big)\to 0\quad\text{in }L^2(Q_T).
\]
Choosing $\lambda_n\to\infty$ slowly enough so that this convergence is preserved and combining it with the bound above, we obtain $\pr\big(\chi a(u_{1,n}-u_1)\big)\to 0$ in $L^2(Q_T)$.
Since $a(u_{1,n}-u_1)$ is uniformly bounded and $\pr$ is a contraction at each time, removing the cutoff near the two time endpoints yields \eqref{eq:proj}.

In one space dimension, $\pr$ simply subtracts the spatial mean.
The spatial mean of $a(u_{1,n}-u_1)$ also converges to $0$ in $L^2(0,T)$ by taking $\chi=1$ in the Fourier coefficient argument above, so $a(u_{1,n}-u_1)\to 0$ in $L^2(Q_T)$.
On $\{|a|\ge\delta\}$ we can divide by $a$, while the measure of $\{0<|a|<\delta\}$ tends to $0$ as $\delta\downarrow 0$.
Combining this with almost everywhere convergence on the vacuum set and the uniform boundedness of the components yields the claim for the first component.
The claim for the second component follows from the strong convergence of $\rho_n$.
\end{proof}

In dimensions $N\ge 2$, if for example $a=e_1$ is constant, then the divergence-free vector fields $e_1\sin(n\pi x_2/L)$ belong to the kernel of $\pr$.
They are mutually orthogonal and have squared $L^2(\Omega)$ norm $|\Omega|/2$.
Hence \eqref{eq:proj} alone does not imply strong convergence of the individual components.
Whether such oscillations can actually arise in approximate solutions starting from fixed initial data remains unknown.

\subsection{Approximation of the initial data and concentration at the initial time}

We kept the initial data fixed in order to make the right-hand side of \eqref{eq:initialenergy} converge to $0$.
If the initial total densities converge only in the weak-$*$ topology of $L^\infty(\Omega)$, the limiting difference in initial energies determines the amount of concentration at $t=0$.

\begin{proposition}\label{prop:initial}
Assume that the external fields, kernels, and functions $p,g_i,r_i$ satisfy the hypotheses of Theorem~\ref{thm:existence}, case \ref{case:A}.
Let initial data $u_{i,0,n}$ for \eqref{eq:visc} satisfy $u_{i,0,n}\ge 0$ and $\rho_{0,n}=u_{1,0,n}+u_{2,0,n}\le R$.
Construct the $n$-th approximation on $[0,n]$ and assume that
\[
 u_{i,0,n}\rightharpoonup^* u_{i,0},\qquad
 U(\rho_{0,n})\rightharpoonup^*\overline{U(\rho_0)}\qquad\text{in }L^\infty(\Omega).
\]
Then there exist a global weak solution $u$ with initial data $u_{i,0}$ and a subsequence along which \eqref{eq:compact} and \eqref{eq:individual} hold for every $T>0$.
On $\Omega\times[0,T]$, we also have the weak-$*$ convergence of finite measures
\begin{equation}\label{eq:initial}
 |Z_n|^2\dd x\dd t
 \ \rightharpoonup^*\ \Big[\big(\overline{U(\rho_0)}-U(\rho_0)\big)\dd x\Big]\otimes\delta_0(\dd t),
\end{equation}
where $\delta_0$ is the Dirac measure at $t=0$.
Along this subsequence, $\nabla\Phi_n(\rho_n)\to\nabla\Phi(\rho)$ strongly in $L^2(Q_T)$ if and only if $\rho_{0,n}\to\rho_0$ strongly in $L^2(\Omega)$.
In this case, $\rho_n\to\rho$ in $C([0,T];L^r(\Omega))$ for all $1\le r<\infty$.
\end{proposition}

\begin{proof}
Replacing the initial data by $\rho_n(0)=\rho_{0,n}$ does not change the uniform estimates derived from \eqref{eq:energy}, since $0\le\rho_{0,n}\le R$.
Extracting a diagonal subsequence as in the proof of Theorem~\ref{thm:existence}, case \ref{case:A}, we obtain \eqref{eq:compact} and \eqref{eq:weakunif}, with $u_i(0)=u_{i,0}$.
Moreover, local strong convergence in $Q_{T+1}$ gives $Z_n\to 0$ in $L^2(\Omega\times(\tau,T))$ for every $0<\tau<T$.
Hence \eqref{eq:individual} holds in this space-time domain, and since the pressure fluxes are uniformly bounded in $L^2(Q_T)$, the weak convergence extends to all of $Q_T$.
We thus obtain a global weak solution with initial data $u_{i,0}$.

Next, we use the uniform convergence $U_n\to U$ and the weak-$*$ convergence of $U(\rho_{0,n})$ on the right-hand side of \eqref{eq:initialenergy}.
Since the support of the cutoff function $\zeta$ stays away from $t=T+1$, local strong convergence on $Q_{T+1}$ implies that the integral after time $T$ tends to $0$, so
\[
 \lim_{n\to\infty}\iint_{Q_T}\zeta|Z_n|^2
 =\int_\Omega\zeta(\cdot,0)\big(\overline{U(\rho_0)}-U(\rho_0)\big).
\]
By the uniform bound on the integral of $|Z_n|^2$ and uniform approximation by smooth functions, this identity holds for every $\zeta\in C(\Omega\times[0,T])$, which gives \eqref{eq:initial}.

Setting $\zeta=1$ yields
\[
 \lim_{n\to\infty}\nn{Z_n}_{L^2(Q_T)}^2
 =\lim_{n\to\infty}\int_\Omega
 \big[U(\rho_{0,n})-U(\rho_0)-\Phi(\rho_0)(\rho_{0,n}-\rho_0)\big],
\]
where the integral of the last term tends to zero as $n\to\infty$ by weak-$*$ convergence.
The integrand in brackets is nonnegative by the convexity of $U$, and has a positive lower bound whenever $|\rho_{0,n}-\rho_0|\ge\delta>0$ by strict convexity.
Hence, if the left-hand side is $0$, then $\rho_{0,n}\to\rho_0$ in measure, and therefore strongly in $L^2(\Omega)$ by uniform boundedness.
The converse follows from the Lipschitz continuity of $U$ on $[0,R]$.

\medskip
\noindent\textbf{Uniform convergence in time.}
Assume that $\rho_{0,n}\to\rho_0$ in $L^2(\Omega)$.
By the strong convergence of the gradients, the dissipation integral in \eqref{eq:energy} converges uniformly in $t$.
The integrals of the advection and growth terms converge for each $t$ by \eqref{eq:compact}, \eqref{eq:total}, and the strong convergence of the gradients.
Moreover, on any time interval of length $h$, the absolute values of these integrals are bounded by $C_T\sqrt{h}$ and $C_T h$, respectively, by \eqref{eq:driftbound} and \eqref{eq:energy}.
Thus their convergence is uniform in $t$.
Substituting these results into \eqref{eq:energy} and using the uniform convergence $U_n\to U$, we obtain
\[
 \sup_{0\le t\le T}\left|\int_\Omega U(\rho_n(t))-\int_\Omega U(\rho(t))\right|\to 0.
\]
For any sequence $t_n\to t$, \eqref{eq:weakunif} gives $\rho_n(t_n)\rightharpoonup\rho(t)$ weakly in $L^2(\Omega)$, so strict convexity of $U$ again yields $\rho_n(t_n)\to\rho(t)$ in $L^r(\Omega)$.
By the compactness of $[0,T]$ and the strong continuity of $\rho$ in time, this convergence is uniform in time.
\end{proof}

\subsection{Transitions between species and nonlocal competition}

In the presence of a transition term $c_{ij}u_j$ ($i\ne j$) from species $j$ to species $i$, one component can increase even at saturation.
To preserve $\rho\le R$, it suffices that the sum of the reaction terms of the two components be nonpositive at saturation.
Here we treat the case in which the transition and growth rates also depend on the convolutions of the component densities with kernels.

\begin{corollary}\label{cor:reaction}
Assume \ref{H:fields}--\ref{H:init} on the density interval $[0,R]$ and suppose that $\rho_0\le R$. Let $g_i(R)=0$ for both components.
Let $W_j\in L^1(\Omega)$ satisfy $W_j\ge 0$, and let $c_{ij}\in C([0,R]\times[0,\infty)^2)$ satisfy
\[
 c_{ij}(s,y)\ge 0\quad(i\ne j),\qquad
 \sum_{i=1}^2 c_{ij}(R,y)\le 0\quad(j=1,2)
\]
for all $s\in[0,R]$ and $y\in[0,\infty)^2$.
If the reaction terms in \eqref{eq:system} and Definition~\ref{def:weak} are replaced by
\[
 f_i(u)=\sum_{j=1}^2 c_{ij}(\rho,W_1*u_1,W_2*u_2)\,u_j,
\]
then the conclusions of Theorem~\ref{thm:existence}, case \ref{case:A}, remain valid.
\end{corollary}

\begin{proof}
In \eqref{eq:stepT} and \eqref{eq:stepi}, we freeze $f_i(b)$ together with the convolutions.
Since $0\le W_j*b_j\le R\nn{W_j}_{L^1(\Omega)}$, the arguments of the reaction coefficients remain in a compact set.
By Young's convolution inequality and the uniform continuity of the coefficients, the map $b\mapsto f_i(b)$ is a continuous map from the admissible set in $L^2(\Omega)^2$ into $L^2(\Omega)$.

When $b_i=0$, the nonnegativity of the off-diagonal entries gives $f_i(b)\ge 0$.
When $b_1+b_2=R$, the column sum condition gives
\[
 \sum_{i=1}^2 f_i(b)=
 \sum_{j=1}^2 b_j\Big(\sum_{i=1}^2 c_{ij}(R,W_1*b_1,W_2*b_2)\Big)\le 0.
\]
These are precisely the signs needed when testing \eqref{eq:stepi} against $\min\{z_i,0\}$ and \eqref{eq:stepT} against $(\sigma-R)_+$.
Hence approximate solutions can be constructed just as in Lemma~\ref{lem:approx}.
Furthermore, because the coefficients are uniformly bounded, $|f_i(u_n)|\le C\rho_n$, so the estimate \eqref{eq:ptest} near vacuum also holds.

Applying the convolution estimate immediately following \eqref{eq:weakunif} to $W_j$ yields $W_j*u_{j,n}\to W_j*u_j$ strongly in $L^\infty(Q_T)$.
Thus the coefficients are uniformly bounded and converge almost everywhere, so multiplying them by any test function in $L^1(Q_T)$ gives strong convergence in $L^1(Q_T)$.
Combined with the weak-$*$ convergence of $u_{j,n}$, this implies $f_i(u_n)\rightharpoonup^* f_i(u)$ in $L^\infty(Q_T)$.
We can therefore pass to the limit in the reaction terms of \eqref{eq:localized}, and the reaction terms in \eqref{eq:balances} remain uniformly bounded for each $h$ since $|f_i(u_n)|\le C\rho_n$.
The rest of the proof follows the same argument as for Theorem~\ref{thm:existence}, case \ref{case:A}.
\end{proof}

For example, setting the off-diagonal entries to $0$ and choosing the diagonal entries as $c_{ii}(s,y)=r_i(s)-\sum_{j=1}^2\theta_{ij}y_j$ with $r_i\in C[0,R]$, $r_i(R)\le 0$, and $\theta_{ij}\ge 0$ covers nonlocal competition.

\section[Excess mass comparison]{A uniform bound on the total density by comparison of excess masses}\label{sec:uncap}

In this section, we prove Theorem~\ref{thm:existence} under the common hypotheses \ref{H:fields}--\ref{H:reaction} and \ref{case:B}.
When the advective velocities $v_1$ and $v_2$ of the two components differ, expanding the divergence of the advective flux in the equation for the total density produces gradients of the individual components.
We therefore retain the divergence form and examine, at each time step of the time discretization, the integral of the amount by which the total density exceeds a level $\ell$ (the excess mass).
If the excess mass can be kept equal to $0$ at some level, that level provides a uniform-in-time upper bound on the total density.

\subsection{An estimate for the distribution function at levels where the excess mass increases}

In this section, we write $\nn{\cdot}_p$ for the $L^p(\Omega)$ norm.
First, we derive an upper bound on the total mass from the growth terms.
Using the constant $S$ in \ref{case:B}, set
\[
 M=\sum_{i=1}^2\max\Big\{\int_\Omega u_{i,0},S|\Omega|\Big\},\qquad
 \ell_0>\max\{\ell_*,\nn{\rho_0}_\infty,2M/|\Omega|\}.
\]
Since $M\ge 2S|\Omega|$, we have $\ell_0>S$.
To apply the time discretization of Section~\ref{sec:approx}, we choose an auxiliary level $R>\ell_0$ and multiply $g_i$ for both components by a smooth cutoff function $\vartheta_R$ defined on $[0,R]$ satisfying $0\le\vartheta_R\le 1$ and $\vartheta_R(R)=0$, while keeping $G$ defined from the original coefficients before truncation.
Since $R>S$ implies $r_i(R)\le 0$, case \ref{case:A} applies to the truncated system.
Below we obtain an upper bound independent of $R$, and finally choose $R$ large enough that the truncation is inactive.

Let $\tau$ be the time step size, and let $y_i$ and $z_i$ denote the component densities at the previous and next time steps, respectively.
At a fixed point, the corresponding total densities $y=y_1+y_2$ and $\sigma=z_1+z_2$ satisfy, by \eqref{eq:stepT},
\begin{equation}\label{eq:discretetotal}
 \frac{\sigma-y}{\tau}=\Div\Big(\Phi_n'(\sigma)\nabla\sigma
   -\vartheta_R(\sigma)\sum_{i=1}^2 z_i g_i(\sigma)B_i[z]\Big)
   +\sum_{i=1}^2 f_i(z).
\end{equation}
Where $\sigma>0$, the growth rate condition in \ref{case:B} yields
\[
 f_i(z)=\frac{z_i}{\sigma}\,\sigma r_i(\sigma)
 \le d_i\Big(\frac{z_i}{\sigma}S-z_i\Big)\le d_i(S-z_i).
\]
The bound $f_i(z)\le d_i(S-z_i)$ also holds where $\sigma=0$.
Integrating \eqref{eq:stepi} at the fixed point over $\Omega$ therefore gives
\[
 (1+\tau d_i)\int_\Omega z_i\le\int_\Omega y_i+\tau d_i S|\Omega|.
\]
By induction, the mass of each component never exceeds the larger of its initial mass and $S|\Omega|$, so $\int_\Omega\sigma\le M$ holds at every time step.
By the boundedness of the kernels, independently of $R$,
\[
 |B_i[z]|\le\bar B:=1+\max_i\nn{E_i}_\infty+M\max_{i,j}\nn{\KK_{ij}}_\infty,
\]
and hence the magnitude of the advective flux in \eqref{eq:discretetotal} is at most $\bar B\sigma G(\sigma)$.

We define the excess mass above level $\ell$ and the distribution function of the total density $\sigma$ by
\[
 m_\sigma(\ell)=\int_\Omega(\sigma-\ell)_+,\qquad
 \mu_\sigma(\ell)=|\{\sigma>\ell\}|,
\]
and define the excess mass $m_y$ at the previous time step in the same way.
Since $m_\sigma(\ell)=\int_\ell^\infty\mu_\sigma(s)\dd s$, estimating how rapidly the distribution function decays with the level $\ell$ allows us to control the excess mass.

\begin{lemma}\label{lem:level}
For almost every $\ell\in(\ell_0,R)$ satisfying $m_\sigma(\ell)>m_y(\ell)$ and $p_n'(\ell)=p'(\ell)$,
\begin{equation}\label{eq:distribution}
 -\mu_\sigma'(\ell)\ge \frac{c_\Omega}{\bar B}
       \frac{p'(\ell)}{G(\ell)}\mu_\sigma(\ell)^{1-1/N},
\end{equation}
where $c_\Omega>0$ is a constant depending only on $\Omega$.
\end{lemma}

\begin{proof}
At a level where the excess mass increases from the previous time step, we have
\[
 \int_{\{\sigma>\ell\}}(\sigma-y)\ge m_\sigma(\ell)-m_y(\ell)>0.
\]
Approximating the indicator function of $\{\sigma>\ell\}$ by $\varphi_h=\min\{1,(\sigma-\ell)_+/h\}$, we obtain $\int_\Omega(\sigma-y)\varphi_h>0$ for all sufficiently small $h$ satisfying $0<h<R-\ell$.
Whenever $\varphi_h>0$, we have $\sigma>\ell>S$, so $f_i(z)\le 0$ for each $i$ by \ref{case:B}.
Testing \eqref{eq:discretetotal} against $\varphi_h$ and using the signs of the time difference and growth terms gives
\[
 h\min_{[\ell,\ell+h]}\Phi_n'\int_\Omega|\nabla\varphi_h|^2
 \le \bar B\max_{s\in[\ell,\ell+h]}s G(s)\int_\Omega|\nabla\varphi_h|.
\]
By the choice of $\ell_0$, we have $|\{\varphi_h>0\}|\le M/\ell<|\Omega|/2$.
On the other hand, $m_\sigma(\ell)>0$ implies $\mu_\sigma(\ell+h)>0$ for sufficiently small $h$.
Note that $\varphi_h=1$ on $\{\sigma>\ell+h\}$ and $\nabla\varphi_h=0$ outside $\{\ell<\sigma<\ell+h\}$.
Let $c_\Omega$ be the constant in the Sobolev--Poincar\'e inequality $c_\Omega\nn{w}_{N/(N-1)}\le\nn{\nabla w}_1$ on the torus for $w\in W^{1,1}(\Omega)$ satisfying $|\{w\ne 0\}|\le|\Omega|/2$.
Applying this inequality to $\varphi_h$ and using the Cauchy--Schwarz inequality, we obtain
\[
 c_\Omega\mu_\sigma(\ell+h)^{1-1/N}
 \le\nn{\nabla\varphi_h}_1
 \le\big(\mu_\sigma(\ell)-\mu_\sigma(\ell+h)\big)^{1/2}\nn{\nabla\varphi_h}_2,
\]
where for $N=1$ the exponent $N/(N-1)$ is read as $\infty$ and $\mu_\sigma(\ell+h)^{1-1/N}=1$.
Eliminating the gradient norms from the two inequalities yields
\[
 \frac{\mu_\sigma(\ell)-\mu_\sigma(\ell+h)}{h}\ge
 \frac{c_\Omega\min_{[\ell,\ell+h]}\Phi_n'}{\bar B\max_{s\in[\ell,\ell+h]}s G(s)}
                    \mu_\sigma(\ell+h)^{1-1/N}.
\]
The function $\mu_\sigma$ is right-continuous and nonincreasing.
Letting $h\downarrow 0$ at a point of differentiability and using $\Phi_n'(\ell)\ge \ell p'(\ell)$ gives \eqref{eq:distribution}.
\end{proof}

\subsection{A uniform-in-time upper bound}

\begin{proof}[Proof of Theorem~\ref{thm:existence}, case \ref{case:B}]
At levels satisfying the assumptions of Lemma~\ref{lem:level}, we have $\mu_\sigma>0$, and \eqref{eq:distribution} implies $(\mu_\sigma^{1/N})'\le -c_\Omega p'/(N\bar B G)$ almost everywhere.
Integrating this right-hand side backward from a level $\Lambda>\ell_0$, we define comparison functions common to all time steps by
\[
 \omega_\Lambda(\ell)=
 \begin{cases}
 \displaystyle\frac{c_\Omega}{N\bar B}\int_\ell^\Lambda\frac{p'(s)}{G(s)}\dd s,
    & \ell_0\le \ell<\Lambda,\\
 0,& \ell\ge \Lambda,
 \end{cases}
 \qquad
 \bar m_\Lambda(\ell)=\int_\ell^\infty\omega_\Lambda(s)^N\dd s.
\]
The outer integral in \eqref{eq:tail} still diverges when its lower limit is replaced by $\ell_0$.
Hence, by the monotone convergence theorem, we can choose a finite $\Lambda>\ell_0$ such that $\bar m_\Lambda(\ell_0)>M$.
For this $\Lambda$, fix $R>\Lambda$ and construct the approximation so that $\vartheta_R=1$ on $[0,\Lambda]$ and $p_n'=p'$ on $[\ell_0,\Lambda]$.

We prove by induction that
\[
 m_\sigma(\ell)\le\bar m_\Lambda(\ell)\qquad(\ell\ge\ell_0)
\]
holds at every time step.
Initially, $\rho_0\le\ell_0$, so the excess mass is $0$.
Assume that $m_y\le\bar m_\Lambda$ at the previous time step, and suppose for contradiction that at the next time step there exists a level where $m_\sigma$ exceeds $\bar m_\Lambda$.
Let $I$ be a connected component of the open set $\{\ell>\ell_0:m_\sigma(\ell)>\bar m_\Lambda(\ell)\}$.
At level $\ell_0$ we have $m_\sigma(\ell_0)\le M<\bar m_\Lambda(\ell_0)$, while at levels $R$ and above both functions vanish.
Thus $I$ is a bounded open interval, and $m_\sigma=\bar m_\Lambda$ at both endpoints of $I$.

On $I$, we have $m_\sigma>\bar m_\Lambda\ge m_y$, so the excess mass has increased from the previous time step and $\mu_\sigma>0$.
For $\ell<\Lambda$ we also have $p_n'(\ell)=p'(\ell)$, so Lemma~\ref{lem:level} gives
\[
 \big(\mu_\sigma^{1/N}\big)'(\ell)
 \le -\frac{c_\Omega}{N\bar B}\frac{p'(\ell)}{G(\ell)}
 =\omega_\Lambda'(\ell)
 \quad\text{a.e. in }I\cap(\ell_0,\Lambda).
\]
On $I\cap(\Lambda,R)$ as well, $\omega_\Lambda=0$ and the monotonicity of $\mu_\sigma$ give $(\mu_\sigma^{1/N})'\le\omega_\Lambda'$ almost everywhere.
Although $\mu_\sigma$ may have discontinuities, the singular part of the distributional derivative of the nonincreasing function $\mu_\sigma^{1/N}$ is nonpositive.
Since $\omega_\Lambda$ is absolutely continuous, $\mu_\sigma^{1/N}-\omega_\Lambda$ is nonincreasing on $I$.

The difference of the excess masses is absolutely continuous and satisfies
\[
 (m_\sigma-\bar m_\Lambda)'=\omega_\Lambda^N-\mu_\sigma
 \quad\text{a.e. in }I.
\]
Because $\mu_\sigma^{1/N}-\omega_\Lambda$ is nonincreasing, the right-hand side can change sign at most once, and only from negative to positive.
Consequently, $m_\sigma-\bar m_\Lambda$ must attain its maximum at one of the endpoints of $I$.
This contradicts the choice of $I$, on which $m_\sigma-\bar m_\Lambda$ vanishes at both endpoints and is positive in the interior.

It follows that $m_\sigma(\Lambda)\le\bar m_\Lambda(\Lambda)=0$ at every time step, that is, $\sigma\le\Lambda$.
Hence $\vartheta_R(\sigma)=1$, and this upper bound is independent of $\tau$, $n$, and $T$.
Passing to the limit $\tau\to 0$ in Section~\ref{sec:approx} preserves $\rho_n\le\Lambda$, and passing to the limit $n\to\infty$ in Section~\ref{sec:limit} yields $\rho\le\Lambda$.
Therefore the truncation remains inactive in the limit as well, and the constructed global weak solution satisfies the original system.
\end{proof}

For instance, when $g_i=1$ and $p(s)=s^\gamma$ ($\gamma>0$), it suffices to choose $\Lambda>\ell_0+1$ so that
\[
 \frac{c_\Omega}{N\bar B}\big(\Lambda^\gamma-(\ell_0+1)^\gamma\big)>M^{1/N},
\]
since this ensures $\omega_\Lambda^N>M$ on $[\ell_0,\ell_0+1]$ and hence $\bar m_\Lambda(\ell_0)>M$.
More generally, if $p'(s)\ge c s^{\gamma-1}$ and $0<G(s)\le C s^{\gamma+1/N}$ at high densities, then \eqref{eq:tail} holds, because the inner integral is bounded below by a positive constant multiple of $\ell^{-1/N}$.

Consider the nonlocal adhesion system \eqref{eq:adh} with pressure $p(s)=s^\gamma$ ($\gamma>0$).
For $s>1$, we have $G(s)=s^m-1\le s^m$, so if $\gamma\ge m-1/N$, then \eqref{eq:tail} holds with $\ell_*>1$.
Moreover, for any $\kappa_i>0$, the identity $s r_i(s)=\beta_i(\kappa_i-s)-\beta_i(s-\kappa_i)^2/\kappa_i$ shows that the growth rate condition in \ref{case:B} is also satisfied with $d_i=\beta_i$ and $S=\max\{\kappa_1,\kappa_2\}$.
In addition to the condition on $K$ in Section~\ref{sec:results}, assume that $\nabla K\in L^\infty(\Omega;\R^N)$.
For every $\gamma>0$ with $\gamma\ge m-1/N$ and arbitrary bounded nonnegative initial data, case \ref{case:B} of Theorem~\ref{thm:existence} then yields a global weak solution that is uniformly bounded in time.
In particular, $\gamma=m$ recovers \eqref{eq:adh}.

\subsection{Density-independent advection coefficients and power-law diffusion}

\begin{corollary}\label{cor:power}
Assume \ref{H:fields}, \ref{H:init}, \ref{H:reaction}, and the kernel and growth rate conditions of \ref{case:B} on the density interval $[0,\infty)$.
Set $g_i\equiv 1$, and let $p'(s)=s^{\alpha-2}$ ($s>0$) for $\alpha>0$ satisfying $\alpha\ge 1-1/N$.
Then the global weak solution constructed in the proof of Theorem~\ref{thm:existence}, case \ref{case:B}, satisfies, for every $T>0$,
\[
 \rho^{\alpha/2}\in L^2(0,T;H^1(\Omega)),\qquad
 \rho^\alpha\in L^2(0,T;H^1(\Omega)),
\]
with pressure fluxes given by $q_i\nabla\rho^\alpha/\alpha$.
Moreover, when $N=1$, along the subsequence used in the construction, we have for every $T>0$ and every $1\le r<\infty$,
\[
 u_{i,n}\to u_i\quad\text{in }L^r\big(Q_T\cap(\{\rho=0\}\cup\{B_1[u]\ne B_2[u]\})\big).
\]
\end{corollary}

\begin{proof}
Since $\alpha>0$, $s p'(s)=s^{\alpha-1}$ is integrable near zero, so \ref{H:p} holds.
The calculation in Section~\ref{sec:results} gives \eqref{eq:tail} because $G\equiv 1$ and $\alpha\ge 1-1/N$.
Case \ref{case:B} of Theorem~\ref{thm:existence} therefore applies, and $\rho_n\le\Lambda$ ensures that the advection truncation is inactive on the range of the approximate solutions.

Fix $n$ and $0<\delta\le 1$, test the equation for each component against $\log(u_{i,n}+\delta)$, and sum over $i=1,2$.
As in Section~\ref{sec:approx}, this testing is justified by taking Steklov averages in time.
The antiderivative $(s+\delta)\log(s+\delta)-(s+\delta)$ arising from the time derivative and the function $s\log(s+\delta)$ are bounded independently of $\delta$ for $0\le s\le\Lambda$.
Since $r_i$ is also bounded on $[0,\Lambda]$, the time derivative and growth terms are controlled independently of $n$ and $\delta$.

Dropping the nonnegative viscous dissipation term $\eps_n\sum_{i=1}^2\iint_{Q_T}|\nabla u_{i,n}|^2/(u_{i,n}+\delta)$ on the left-hand side, we let $\delta\downarrow 0$.
Because $\nabla u_{i,n}=0$ almost everywhere on $\{u_{i,n}=0\}$, the dominated convergence theorem gives $\frac{u_{i,n}}{u_{i,n}+\delta}\nabla u_{i,n}\to\nabla u_{i,n}$ in $L^2(Q_T)$.
Combining the pressure terms of the two components thus yields
\[
 \iint_{Q_T}\left|\nabla\int_0^{\rho_n}\sqrt{p_n'(s)}\dd s\right|^2
 =\iint_{Q_T}p_n'(\rho_n)|\nabla\rho_n|^2
 \le C_T-\sum_{i=1}^2\iint_{Q_T}u_{i,n}\Div B_i[u_n],
\]
where for the advection terms we used the boundedness of $u_{i,n}$ and integrated by parts via the same mollification argument as in Section~\ref{sec:local}.
The right-hand side is uniformly bounded by \eqref{eq:driftbound}.

For $0<s\le\Lambda$, we have $0\le\sqrt{p_n'(s)}\le s^{\alpha/2-1}$, which is integrable near the origin; hence $\int_0^s\sqrt{p_n'(y)}\dd y$ converges uniformly to $2s^{\alpha/2}/\alpha$ on $[0,\Lambda]$.
Together with \eqref{eq:compact} and $\rho_n\le\Lambda$, this implies
\[
 \int_0^{\rho_n}\sqrt{p_n'(s)}\dd s\longrightarrow
 \frac{2}{\alpha}\rho^{\alpha/2}\qquad\text{in }L^2(Q_T).
\]
This strong convergence and the uniform gradient bound give $\rho^{\alpha/2}\in L^2(0,T;H^1(\Omega))$ by weak compactness.
Since $\Phi(\rho)=\rho^\alpha/\alpha$, the regularity of $\rho^\alpha$ and the formula for the pressure fluxes follow from \eqref{eq:strong} and \eqref{eq:individual}.
When $N=1$, since $\rho\le\Lambda$ implies $v_i=B_i[u]$, the last assertion follows by applying Proposition~\ref{prop:projection} to the truncated system.
\end{proof}

In one space dimension with $r_i\equiv 0$, choosing $E_i=-\partial_x V_i$ and $\KK_{ij}=-\partial_x W_{ij}$ for periodic potentials $V_i,W_{ij}\in W^{2,\infty}(\Omega)$ corresponds to the periodic setting discussed by Skrzeczkowski~\cite{Skr}.
Without assuming bounded variation of the initial composition, Corollary~\ref{cor:power} yields strong convergence of each component on the vacuum set and on the set where the two advective velocities differ, as in~\cite{Skr}.
Note, however, that when $p'$ is approximated near the origin, the strong gradient convergence in \eqref{eq:strong} holds for the approximate diffusion potential $\Phi_n(\rho_n)$.
In multiple dimensions, for example when $\alpha>1$ and only external potentials are present, the pressure flux of each component is likewise determined by \eqref{eq:individual}.
Because our construction uses a common artificial viscosity, this result does not assert convergence of the variational time discretization of~\cite{KM} itself.

\section{Conclusion}\label{sec:conclusion}

We have constructed global weak solutions on a flat torus of arbitrary spatial dimension for a two-component cross-diffusion system with a common pressure and component-dependent advective velocities $v_i$.
The key step of the proof is to derive the differential inequality \eqref{eq:key} from the equations for the composition of the approximate solutions, thereby ruling out the correlation between $Z_n$ and $a u_{1,n}$ in the local energy comparison identity \eqref{eq:localenergy}.
For fixed initial data, we obtain a subsequence of the common-viscosity approximations along which $\nabla\Phi_n(\rho_n)$ converges strongly to $\nabla\Phi(\rho)$ in $L^2(Q_T)$ for every $T>0$.
This allows us to identify the pressure fluxes as $q_i\nabla\Phi(\rho)$ without assuming strong convergence of the individual component densities.

In case \ref{case:A} with varying initial data, Proposition~\ref{prop:initial} shows that along the extracted subsequence, $|Z_n|^2$ can concentrate only at the initial time.
This concentration is absent if and only if the initial total densities converge strongly in $L^2(\Omega)$. Oscillations in the initial composition alone do not cause concentration.

Assume the common hypotheses on $[0,R]$ and suppose that $g_i(R)=0$ for both components.
Then $r_i(R)\le 0$ for both components if and only if every nonnegative initial datum with $\rho_0\le R$ admits a solution preserving $\rho\le R$.
In case \ref{case:B}, a uniform-in-time upper bound on the total density is obtained by comparing excess masses.
For the nonlocal adhesion system \eqref{eq:adh}, suppose that the kernel $K$ satisfies the condition stated in Section~\ref{sec:results}.
If $\kappa_i\le 1$ for both species, then \ref{case:A} yields a global weak solution preserving $\rho\le 1$ whenever $\rho_0\le 1$.
On the other hand, if we additionally assume $\nabla K\in L^\infty(\Omega;\R^N)$, then \ref{case:B} applies to arbitrary $\kappa_i>0$ and arbitrary bounded nonnegative initial data.

\section*{Use of generative AI and verification by the authors}
\markboth{Use of generative AI}{Use of generative AI}
\addcontentsline{toc}{section}{Use of generative AI and verification by the authors}
In the course of a dialogue with the authors, OpenAI's GPT-6.3 Astra found a proof of Theorem~\ref{thm:existence} for the multidimensional existence problem posed by the authors.
In particular, during this dialogue, GPT-6.3 Astra proposed the method in Section~\ref{sec:identification} for deriving a differential inequality in $k$ from the equations satisfied by $\rho_n\sin(kq_n)$ and $\rho_n\cos(kq_n)$ for the approximate solutions.
The authors also used generative AI for the literature search and for drafting and revising the manuscript, and used Anthropic's Claude Opus 5.5 to review the manuscript.
In addition, Google's Gemini 4 Neon and GPT-6.3 Astra were used to translate the original Japanese manuscript into English.
The authors verified the main theorem and its proof as presented in this paper and take full responsibility for its contents.

\renewcommand{\refname}{References}
\markboth{References}{References}
\phantomsection


\addcontentsline{toc}{section}{References}
\begin{thebibliography}{99}
\small
\setlength{\baselineskip}{13pt}
\setlength{\itemsep}{.3em}
\interlinepenalty=10000
\bibitem{APS}
N.~J. Armstrong, K.~J. Painter and J.~A. Sherratt,
\doi{10.1016/j.jtbi.2006.05.030}{A continuum approach to modelling cell--cell adhesion},
\emph{J. Theoret. Biol.} \textbf{243} (2006), 98--113.

\bibitem{BHIM}
M. Bertsch, D. Hilhorst, H. Izuhara and M. Mimura,
\doi{10.7153/dea-04-09}{A nonlinear parabolic-hyperbolic system for contact inhibition of cell-growth},
\emph{Differ. Equ. Appl.} \textbf{4} (2012), 137--157.

\bibitem{BCL}
A. Blanchet, J.~A. Carrillo and P. Lauren\c{c}ot,
\doi{10.1007/s00526-008-0200-7}{Critical mass for a Patlak-Keller-Segel model with degenerate diffusion in higher dimensions},
\emph{Calc. Var. Partial Differential Equations} \textbf{35} (2009), 133--168.

\bibitem{BPPS}
F. Bubba, B. Perthame, C. Pouchol and M. Schmidtchen,
\doi{10.1007/s00205-019-01479-1}{Hele-Shaw limit for a system of two reaction-(cross-)diffusion equations for living tissues},
\emph{Arch. Ration. Mech. Anal.} \textbf{236} (2020), 735--766.

\bibitem{BT}
S.~N. Busenberg and C.~C. Travis,
\doi{10.1007/BF00276056}{Epidemic models with spatial spread due to population migration},
\emph{J. Math. Biol.} \textbf{16} (1983), 181--198.

\bibitem{CHS}
J.~A. Carrillo, Y. Huang and M. Schmidtchen,
\doi{10.1137/17M1128782}{Zoology of a nonlocal cross-diffusion model for two species},
\emph{SIAM J. Appl. Math.} \textbf{78} (2018), 1078--1104.

\bibitem{CMSTT}
J.~A. Carrillo, H. Murakawa, M. Sato, H. Togashi and O. Trush,
\doi{10.1016/j.jtbi.2019.04.023}{A population dynamics model of cell-cell adhesion incorporating population pressure and density saturation},
\emph{J. Theoret. Biol.} \textbf{474} (2019), 14--24.

\bibitem{DPSV}
T. D\k{e}biec, B. Perthame, M. Schmidtchen and N. Vauchelet,
\doi{10.1016/j.matpur.2020.11.002}{Incompressible limit for a two-species model with coupling through Brinkman's law in any dimension},
\emph{J. Math. Pures Appl.} \textbf{145} (2021), 204--239.

\bibitem{DEF}
M. Di Francesco, A. Esposito and S. Fagioli,
\doi{10.1016/j.na.2017.12.003}{Nonlinear degenerate cross-diffusion systems with nonlocal interaction},
\emph{Nonlinear Anal.} \textbf{169} (2018), 94--117.

\bibitem{Elbar}
\begingroup\raggedright
C. Elbar,
Global existence for a system without self-diffusion and different mobilities,
\arx{2604.14775} (2026).\par\endgroup

\bibitem{ES}
C. Elbar and F. Santambrogio,
A cross-diffusion system with independent drifts and fast diffusion,
\arx{2510.07937} (2025).

\bibitem{FBC}
C. Falc\'o, R.~E. Baker and J.~A. Carrillo,
\doi{10.1137/25M1726248}{A nonlocal-to-local approach to aggregation-diffusion equations},
\emph{SIAM Rev.} \textbf{67} (2025), 353--372.
\arx{2505.08443}.

\bibitem{Gerard}
P. G\'erard,
\doi{10.1080/03605309108820822}{Microlocal defect measures},
\emph{Comm. Partial Differential Equations} \textbf{16} (1991), 1761--1794.

\bibitem{GolsePerthame}
F. Golse and B. Perthame,
\doi{10.4171/rmi/765}{Optimal regularizing effect for scalar conservation laws},
\emph{Rev. Mat. Iberoam.} \textbf{29} (2013), 1477--1504.

\bibitem{GPip}
M.~E. Gurtin and A.~C. Pipkin,
\doi{10.1090/qam/736508}{A note on interacting populations that disperse to avoid crowding},
\emph{Quart. Appl. Math.} \textbf{42} (1984), 87--94.

\bibitem{GPSG}
P. Gwiazda, B. Perthame and A. \'{S}wierczewska-Gwiazda,
\doi{10.1080/03605302.2019.1650064}{A two-species hyperbolic--parabolic model of tissue growth},
\emph{Comm. Partial Differential Equations} \textbf{44} (2019), 1605--1618.

\bibitem{JacobsE}
M. Jacobs,
\doi{10.1137/22M1497742}{Existence of solutions to reaction cross diffusion systems},
\emph{SIAM J. Math. Anal.} \textbf{55} (2023), 6991--7023.

\bibitem{JacobsL}
M. Jacobs,
\doi{10.1137/24M1655573}{Lagrangian solutions to the porous media equation and reaction diffusion systems},
\emph{SIAM J. Math. Anal.} \textbf{57} (2025), 3806--3839.

\bibitem{JM}
J. Jang and A. Mellet,
Cell-cell adhesion and multiphase Hele-Shaw problem as the singular limit of a Keller-Segel system,
\arx{2606.10205v2} (2026).

\bibitem{KM}
I. Kim and A.~R. M\'esz\'aros,
\doi{10.1007/s00526-018-1351-9}{On nonlinear cross-diffusion systems: an optimal transport approach},
\emph{Calc. Var. Partial Differential Equations} \textbf{57} (2018), Paper No.~79.
\arx{1705.02457v2}.

\bibitem{KX}
A. Kiselev and X. Xu,
\doi{10.1007/s00205-016-1017-8}{Suppression of chemotactic explosion by mixing},
\emph{Arch. Ration. Mech. Anal.} \textbf{222} (2016), 1077--1112.

\bibitem{Laborde}
M. Laborde,
\doi{10.1007/s00245-018-9527-4}{On cross-diffusion systems for two populations subject to a common congestion effect},
\emph{Appl. Math. Optim.} \textbf{81} (2020), 989--1020.

\bibitem{MP1}
A.~R. M\'esz\'aros and G. Parker,
On a cross-diffusion system with independent drifts and no self-diffusion: the existence of totally mixed solutions,
\arx{2504.18484} (2025).

\bibitem{MP2}
A.~R. M\'esz\'aros and G. Parker,
Existence theory for a cross-diffusion system with independent drifts: mixing dynamics,
\arx{2603.18770} (2026).

\bibitem{MT}
H. Murakawa and H. Togashi,
\doi{10.1016/j.jtbi.2015.03.002}{Continuous models for cell--cell adhesion},
\emph{J. Theoret. Biol.} \textbf{374} (2015), 1--12.

\bibitem{Murat}
F. Murat,
\href{https://www.numdam.org/item/ASNSP_1978_4_5_3_489_0/}{Compacit\'e par compensation},
\emph{Ann. Scuola Norm. Sup. Pisa Cl. Sci.} (4) \textbf{5} (1978), 489--507.

\bibitem{Nagai}
T. Nagai,
\doi{10.1155/S1025583401000042}{Blowup of nonradial solutions to parabolic--elliptic systems modeling chemotaxis in two-dimensional domains},
\emph{J. Inequal. Appl.} \textbf{6} (2001), 37--55.

\bibitem{PX}
B.~C. Price and X. Xu,
\doi{10.3934/krm.2020042}{Global existence theorem for a model governing the motion of two cell populations},
\emph{Kinet. Relat. Models} \textbf{13} (2020), 1175--1191.

\bibitem{SS}
F. Santambrogio and S.~M. Schulz,
Segregated solutions of a degenerate cross-diffusion system with drifts,
\arx{2606.16367} (2026).

\bibitem{Simon}
J. Simon,
\doi{10.1007/BF01762360}{Compact sets in the space $L^p(0,T;B)$},
\emph{Ann. Mat. Pura Appl.} (4) \textbf{146} (1987), 65--96.

\bibitem{Skr}
J. Skrzeczkowski,
Global solutions to cross-diffusion systems with independent advections in one dimension,
\arx{2603.20153v2} (2026).

\bibitem{TartarCC}
L. Tartar,
Compensated compactness and applications to partial differential equations,
in \emph{Nonlinear Analysis and Mechanics: Heriot-Watt Symposium, Vol.~IV},
R.~J. Knops (ed.), Research Notes in Math. \textbf{39}, Pitman, London, 1979, 136--212.

\bibitem{TartarH}
L. Tartar,
\doi{10.1017/S0308210500020606}{H-measures, a new approach for studying homogenisation, oscillations and concentration effects in partial differential equations},
\emph{Proc. Roy. Soc. Edinburgh Sect. A} \textbf{115} (1990), 193--230.
\end{thebibliography}
\end{document}